\documentclass[a4paper, 11pt]{article}
\usepackage[utf8]{inputenc}
\usepackage{graphics,color}\usepackage{pstricks}
\usepackage{amsmath,amssymb,amsthm,graphicx,verbatim,psfrag,mathdots,commath}
\usepackage[colorlinks=true]{hyperref}
\usepackage{multicol}
\usepackage{appendix}
\usepackage[margin = 1in]{geometry}
\usepackage[shortlabels]{enumitem}
\usepackage{mathtools}
\usepackage[T1]{fontenc}
\usepackage{PTSerif}
\usepackage{fancyhdr}

\usepackage{footnote}
\usepackage{comment}
\usepackage[draft]{todonotes}
\usepackage{tikz-cd} 
\usepackage{tikz}
\usetikzlibrary{arrows.meta, positioning, decorations.pathreplacing,calc, matrix}
\hypersetup{
    colorlinks,
    linkcolor=blue,
    urlcolor=blue
}

\newcommand{\fakeSC}[1]{{\footnotesize\MakeUppercase{#1}}}

\usepackage[style=alphabetic, backend=biber, maxbibnames=6]{biblatex}

\DeclareFieldFormat[article]{title}{#1}
\DeclareFieldFormat[inproceedings]{title}{#1}
\renewbibmacro*{in:}{%
  \ifentrytype{article}{}{%
    \printtext{\bibstring{in}\intitlepunct}}}
\newbibmacro*{journal+vol+num}{%
  \printfield{journaltitle}%
  \setunit*{\addspace}%
  \printfield{volume}%
  \printfield{number}%
}

\DeclareBibliographyDriver{article}{%
  \usebibmacro{bibindex}%
  \usebibmacro{begentry}%
  \usebibmacro{author/translator+others}%
  \setunit{\labelnamepunct}\newblock
  \usebibmacro{title}%
  \newunit
  \usebibmacro{journal+vol+num}%
  \newunit
  \usebibmacro{note+pages}%
  \setunit{\addcomma\space}
  \printfield{year}
  \newunit
  \usebibmacro{doi+eprint+url}%
  \newunit
  \usebibmacro{addendum+pubstate}%
  \setunit{\bibpagerefpunct}\newblock
  \usebibmacro{pageref}%
  \usebibmacro{finentry}}

\theoremstyle{plain}
\newtheorem{theorem}{Theorem}[section]
\newtheorem{lemma}[theorem]{Lemma}
\newtheorem{prop}[theorem]{Proposition}
\newtheorem{cor}[theorem]{Corollary}

\theoremstyle{definition}

\usepackage{etoolbox}
\AtBeginEnvironment{proof}{\setcounter{case}{0}}

\theoremstyle{definition}
\newtheorem{definition}{Definition}[section]

\newtheorem*{rem*}{Remark}

\numberwithin{equation}{section}

\graphicspath{ {images/} }

\newcommand{\mb}{\mathbb}
\newcommand{\mc}{\mathcal}

\newcommand{\Z}{\mb{Z}}
\newcommand{\C}{\mb{C}}

\renewcommand{\O}{\mc{O}}

\renewcommand{\P}{\mb{P}}

\newcommand*{\sheafhom}{\mathcal{H}\kern -.5pt om}

\title{Special Double Coverings of Hyperelliptic Curves}
\author{Dishant Saikia}

\date{}

\begin{document}

\maketitle

\begin{abstract}
We study double covers \(C\to H\) of hyperelliptic curves for which
the composite \(C\to H\to\mathbb P^1\) is a Klein four Galois cover.
We describe partitions of the branch locus on $\P^1$, normalized fibre products and Weierstrass-point expressions for the defining line bundles. We use this description to study compatible bielliptic involutions and the coarse moduli of towers with a specified intermediate quotient. When all three maps to the intermediate quotients are ramified and the distinguished map has at least six branch points, we give a direct proof of the injectivity of the Prym map in the range of the Naranjo–-Ortega theorem. We also compute the dimensions of the fibres of the Prym map on fixed Klein components when the distinguished double cover is étale or has two or four branch points.
\end{abstract}

\begingroup
\renewcommand{\thefootnote}{}
\footnotetext{%

}
\endgroup

\bigskip

\section{Introduction}

Double coverings of hyperelliptic curves provide an explicit setting in which to study the relation between the geometry of a covering curve, its ramification and the line bundle defining the covering. A natural question is when the covering curve is itself hyperelliptic or bielliptic, i.e., admits a degree-two map to an elliptic curve. In the latter case, one must distinguish the existence of a bielliptic structure from its compatibility with the specified covering.

Mumford describes connected \'etale double covers of hyperelliptic
curves through partitions of the branch values of the hyperelliptic
map~\cite{Mum74}. We use branch partitions to study double covers
for which the hyperelliptic involution lifts to an involution,
including ramified covers. This description connects the defining
line bundle of a given cover to its intermediate quotients and
leads us to ask how much of the branch data the polarized Prym
variety determines.

Throughout, the curves are smooth, projective and connected
over $\C$. We consider a tower
\begin{equation}
 C\xrightarrow{f}H\xrightarrow{h}\mathbf \P^1,
 \qquad g(H)=g\geq2,\qquad \deg B_f=2n,   \label{eq:assumptions}
\end{equation}
where $f$ is of degree 2, $h$ is the hyperelliptic map and $B_f$ is the branch divisor of $f$. Let $\tau$ be the deck involution of $f$, let $\iota_H$ be the hyperelliptic involution of $H$ and let $\eta$ be the line bundle defining $f$, so that $\eta^{\otimes2}\simeq\mathcal O_H(B_f)$. We write $W$ for the set of Weierstrass points of $H$ and $g^1_2$ for its hyperelliptic divisor class. For \(T\subseteq W\), we put \(W_T=\sum_{w\in T}w\).

We study the case in which $\iota_H$ lifts to an involution of $C$. This is the ``special" property of the double coverings considered here. Equivalently, the composite $h\circ f$ is a Klein four Galois
covering. A lift of order four instead gives a cyclic covering. The preliminary lifting criterion distinguishes these two possibilities.

Costa and Turbek study the general problem of lifting involutions through ramified covers \cite{CT03}. In the Klein case, the covering is described by three disjoint branch sets
$S_1,S_2,S_3\subset\mathbb P^1$, whose cardinalities have the same parity. Its three intermediate double coverings are branched over the pairwise unions of these sets and $C$ is recovered as the normalization of the fibre product of any two intermediate coverings \cite{Par91,GP05,KT23}. We use this description to pass from
the quadratic function fields to the line bundles defining the
maps from $C$ to its intermediate quotients. Theorems \ref{thm:klein-line-bundles} and \ref{thm:intrinsic} give the formula for these line bundles and recover the partition from the data of a specified
double cover $f$.

\begin{quote}
\noindent\textbf{Theorem A (Klein criterion,
Theorem \ref{thm:intrinsic}).}
Recall \eqref{eq:assumptions}. The involution $\iota_H$ lifts to an involution of $C$ if and
only if $B_f=h^*D$ for a reduced divisor $D$ on $\mathbb P^1$
supported away from $h(W)$.
For such $B_f$, the connected double covers of $H$ with branch divisor $h^*D$, up to isomorphism over $id_H$, are indexed by
subsets $T\subseteq W$ of cardinality $t\equiv n\pmod 2$, taken
up to complement, through
\[
\eta\simeq\mathcal O_H\left(W_T+\frac{n-t}{2}g^1_2\right).
\]
For $n=0$, the subsets $\varnothing$ and $W$ are excluded.
The two additional intermediate quotients have genera
$(n+t)/2-1$ and $g+(n-t)/2$.
\end{quote}

A bielliptic involution $\sigma$ is called \emph{compatible} with $f$
when $f\circ\sigma=\iota_H\circ f$. Equivalently, it is a lift of $\iota_H$ with elliptic quotient. Requiring this quotient to have genus one gives the following criterion.

\begin{quote}
\noindent\textbf{Theorem B (Compatible Bielliptic criterion, Theorem \ref{thm:bielliptic}).}
For $n>0$, a compatible bielliptic involution exists if and only if
$1\leq n\leq4$ and there are \(D\) as in Theorem A and \(T\subseteq W\) such that
\[
 B_f=h^*D,\qquad
 \eta\simeq\mathcal O_H\left(W_T+(n-2)g^1_2\right),
 \qquad |T|=4-n.
\]
\end{quote}
 The compatible genus-four case gives the classical Howe curves \cite{How16}. These curves and related fibre products arise in the enumeration of superspecial curves over finite fields and in the
study of decomposed Richelot isogenies \cite{KHH20,KT23}. 

If \(f\) is ramified, \(C\) is bielliptic and \(g(C)\geq6\), then its bielliptic involution is unique and compatible with \(f\) \cite{BKS23}. In genus four and five, Theorem \ref{thm:low-genus-klein} uses Accola's genus formula \cite{Acc69} to give a Klein four presentation of \(C\) with an elliptic intermediate quotient. If \(f\) has no compatible bielliptic involution, this presentation uses the quotient by the product of two commuting bielliptic involutions.

Glass and Pries describe the Hurwitz strata of Klein four covers by the genera of the intermediate quotients \cite{GP05}. We specialize their configuration-space presentations to towers retaining the distinguished quotient in Proposition \ref{thm:moduli} and Theorem \ref{thm:towercomponents}. The components are finite quotients of $\mathcal{M}_{0,2g+2+n}$, indexed by the smaller of the two Weierstrass block sizes. Changing the distinguished quotient in the compatible eight-branch-point family gives the \'etale component $\mathcal{RH}_{g+2,1}$ in Naranjo's notation \cite{Nar96}.

Finally, we use the geometry of Klein towers to reconstruct the
distinguished cover from its polarized Prym and to compute fibre
dimensions on fixed Klein components for small ramification degrees.
Write \(p_i:C\to H_i\) for the three quotient maps, with \(H_1=H\) distinguished, and set \(n_i=|S_i|\). Let \(\Xi\) be the polarization on \(P(C/H_1)\) induced by the principal polarization of \(JC\). Naranjo and Ortega prove global injectivity of the ramified Prym map for double covers of positive-genus curves branched at six or more points \cite[Theorem 1.1]{NO22}. This gives injectivity on the Klein locus in that range. We give a direct proof there when the three $p_i$ are ramified.

\begin{quote}
\noindent\textbf{Theorem C (Prym-Torelli on the Klein locus, Theorem \ref{thm:general-positive-prym}).}\enspace
\itshape
Assume \(g(H_1)\geq2\), \(n_1\geq3\), and \(n_2,n_3>0\). Then the polarized Prym \((P(C/H_1),\Xi)\) determines \(p_1:C\to H_1\) up to isomorphism and the branch configuration up to projective equivalence and interchange of \(S_2,S_3\).
\end{quote}

Starting from the classical Jacobian decomposition \cite{KR89, KT23}, we adapt the automorphism argument of Borówka and Ortega \cite{BO24} to find the two embedded quotient Jacobians. The intersection of the two embedded Jacobians allows us to recover the shared branch values together with their matching. Three matched points determine the identification of the two quotient lines, giving injectivity of the Prym map.

For zero, two and four branch points of $p_1$, we compute the dimensions of the nonempty Prym fibres on a fixed Klein component. If \(H_2\) and \(H_3\) have positive genus, the dimension is \(3-n_1\), given by the freedom to identify the quotient lines after fixing a matching. If one quotient is rational, the dimensions are \(2,1,0\), respectively.

We give a unified and explicit treatment of Klein four towers
with a distinguished intermediate quotient, around a single
branch partition. The paper is organized as follows: Section \ref{sec:degree-four}
establishes the lifting criterion that distinguishes the Klein and
cyclic cases. In the Klein case, Section \ref{sec:klein} expresses the
defining line bundle in terms of Weierstrass points and determines the
genera of the other two quotients (Theorem A). This recovers Mumford's
description for $n=0$ \cite{Mum74} and the hyperelliptic cases of
Bor\'owka and Ortega when one quotient is rational \cite[Section~3]{BO24}. Section \ref{secbe} applies the quotient-genus formulas to compatible bielliptic involutions (Theorem B) and describes how the distinguished quotient can change in genera four and five when compatibility fails (Theorem \ref{thm:low-genus-klein}). Section \ref{sec:moduli} describes the irreducible components of the tower space and their degrees over the branch data (Theorem \ref{thm:towercomponents}) and relates the compatible eight-branch-point family to a classical \'etale hyperelliptic component (Proposition \ref{prop:naranjo-eight-point}). On the Prym side, Theorem C in Section \ref{sec:jacobians-pryms} is a direct independent argument for injectivity of the Prym map in the range of \cite[Theorem 1.1]{NO22}. Finally, Propositions \ref{prop:small-prym-fibres} and \ref{prop:prym-rational-case} compute the fibre dimensions of the Prym map on fixed Klein components with zero, two or four branch points.

\subsection*{Acknowledgements:} The author would like to thank Pawe\l{} Bor\'owka for many helpful discussions, valuable suggestions and his guidance throughout the development of this work. The author has been supported by the Polish National Science Centre project number 2024/54/E/ST1/00330.

\section{Degree-four Galois coverings of \texorpdfstring{$\mathbb{P}^1$}{P1}}
\label{sec:degree-four}

A double covering $f:C\to H$ is described by a line bundle
$\eta\in\operatorname{Pic}(H)$ and a section
$s\in H^0(H,\eta^{\otimes 2})$, with branch divisor $B_f$.
Thus
\[
f_*\mathcal O_C
\simeq
\mathcal O_H\oplus\eta^{-1},
\qquad
\eta^{\otimes 2}\simeq\mathcal O_H(B_f).
\]
For fixed $\eta$ and $B_f$, this determines the covering up to
isomorphism over $H$.

Whenever $h:H\to\mathbb P^1$ is a chosen double covering, we denote its hyperelliptic involution by $\iota_H$. We say that $\iota_H$ lifts to an automorphism $\sigma$ of $C$ if
\[
f \circ \sigma = \iota_H \circ f.
\]
Since $h \circ \iota_H = h$, any such lift is an automorphism of the degree-four covering $\pi = h \circ f$. The order of the lift determines the Galois group.

\begin{lemma}\label{lem:order-of-lift}
Let
\[
C\xrightarrow{f}H\xrightarrow{h}\mathbb P^1
\]
be a tower of double coverings. Let $\tau$ be the deck
involution of $f$ and suppose $\iota_H$ admits a lift $\sigma\in\operatorname{Aut}(C)$. Then $\sigma$ commutes with $\tau$, the two lifts are $\sigma$ and $\tau\sigma$ and exactly one of the following possibilities occurs:
\begin{enumerate}
\item
The covering $f$ is unramified over every ramification point of $h$. Both lifts are involutions and
\[
\operatorname{Gal}(C/\mathbb P^1)\simeq V_4 = (\Z/2\Z)^2.
\]
\item
The covering $f$ is ramified over every ramification point
of $h$. Both lifts have order four with
\[
\sigma^2=\tau,
\qquad
\operatorname{Gal}(C/\mathbb P^1)\simeq\mathbb Z/4\mathbb Z.
\]
\end{enumerate}
\end{lemma}

\begin{proof}
Conjugation by $\sigma$ preserves the deck group of $f$.
Since this group has a unique nontrivial element, we have
$\sigma\tau=\tau\sigma$. Moreover, $f\circ\sigma^2=f$, so this implies $\sigma^2\in\{1,\tau\}$.

Let $w$ be a ramification point of $h$. If $f$ is unramified
over $w$, then $f^{-1}(w)$ consists of two points. The lift $\sigma$ permutes this two-point set, so $\sigma^2$ acts trivially on it. Since $\tau$ exchanges its two points,
$\sigma^2\neq\tau$. Hence $\sigma^2=1$.

If $f$ is ramified over $w$, let $p$ be the unique point above $w$. Choose local parameters $t$ at $w$ and $z$ at $p$
such that
\[
\iota_H^*t=-t,
\qquad
f^*t=z^2.
\]
The lifting relation gives
\[
(\sigma^*z)^2=-z^2.
\]
Thus $\sigma^*z=\pm iz$, so $\sigma^2=\tau$.

The two possibilities cannot occur at different ramification
points of $h$ because $\sigma^2$ is a global automorphism. Finally, $\tau$ and $\sigma$ generate four automorphisms over $\mathbb P^1$. Thus, we have the two possible Galois groups as in the statement.
\end{proof}

In the cyclic case, $B_f$ contains every point of $W$. In
particular, $\deg B_f\geq 2g(H)+2$.

\begin{rem*}[Lifting criterion]
An automorphism $\alpha \in \operatorname{Aut}(H)$ lifts to a double cover with data $(\eta,B_f)$ if and only if $\alpha^*\eta\simeq\eta$ and $\alpha(B_f)=B_f$.    
\end{rem*}

\begin{prop}[Cyclic lifts]
Let $h \colon H \to \mathbb{P}^1$ be hyperelliptic, let $W \leq B_f$ be its ramification divisor, and let $f \colon C \to H$ have reduced branch divisor $B_f$ of degree $2n$. An order-four lift of $\iota_H$ exists precisely when
\[
  B_f = W + h^*D,
\]
where $D$ is reduced and supported away from $h(W)$. In this case every square root of $\mathcal{O}_H(B_f)$ is preserved by $\iota_H$ and gives a cyclic composite.
\end{prop}

\begin{proof}
A lift preserves $B_f$, and Lemma \ref{lem:order-of-lift} forces $W \subset B_f$ in the cyclic case. The remaining points are paired by $\iota_H$, giving the asserted expression. Conversely, put $d = \deg D$, so $n = g + 1 + d$. Since $W \sim (g + 1)g^1_2$, we have $B_f \sim ng^1_2$. If $\eta = \mathcal{O}_H(E)$ is any defining square root, then $E + \iota_H^*E \sim ng^1_2 \sim 2E$, and hence $\iota_H^*\eta \simeq \eta$. The lifting criterion and Lemma \ref{lem:order-of-lift} now give the assertion.
\end{proof}

Throughout the rest of the paper, we focus on the Klein case. In this case there are three subgroups of order $2$, giving three intermediate double covers. This leads to the three-set construction and its even and odd branching cases. In the cyclic case there is a unique subgroup of order $2$ and hence a unique intermediate double cover.

\section{Klein covers and three-set construction}\label{sec:klein}

We use the Klein four case of the branch-data construction for abelian covers \cite{Par91}. The construction is described in terms of three disjoint sets of points on $\mathbb P^1$.

Let
\[
S=S_1\sqcup S_2\sqcup S_3\subset\mathbb P^1
\]
be a disjoint union of finite sets, with
\[
n_i:=|S_i|=2k_i+\epsilon,
\qquad
\epsilon\in\{0,1\}.
\]
We assume that at least two of the sets $S_i$ are nonempty.
Equivalently, each union $S_i\cup S_j$, with $i\neq j$ is
nonempty. This ensures that the three quadratic subextensions
are nontrivial and that the resulting Klein covering is connected.

We put
\[
D_i=\sum_{p\in S_i}p,
\]
and choose homogeneous forms $A_1, A_2 ,A_3$ with zero divisors
$D_1,D_2,D_3$, respectively. The products $A_2 A_3,A_1 A_3,A_1 A_2$ define
double coverings associated with the line bundles
\[
\mathcal O_{\mathbb P^1}\!\left(\frac{n_2+n_3}{2}\right),
\quad
\mathcal O_{\mathbb P^1}\!\left(\frac{n_1+n_3}{2}\right),
\quad
\mathcal O_{\mathbb P^1}\!\left(\frac{n_1+n_2}{2}\right).
\]
The common parity assumption makes these integers.

In terms of function fields, we choose an affine coordinate whose point at infinity lies outside $S$. Using the corresponding affine polynomials and putting $K=\C$, we define
\[
K(C)=K(x)(u,v),
\qquad
u^2=A_2(x)A_3(x),
\qquad
v^2=A_1(x)A_3(x).
\]
Putting $w=\frac{uv}{A_3(x)}$ gives
\[
w^2=A_1(x)A_2(x).
\]

The classes of $A_2 A_3$ and $A_1 A_3$ are independent. The three classes $A_2 A_3,A_1 A_3,A_1 A_2$ are all nontrivial as their branch loci are the nonempty sets:
\[
S_2\sqcup S_3,\qquad
S_1\sqcup S_3,\qquad
S_1\sqcup S_2.
\]
Hence $[K(C):K(x)]=4$ with Galois group $V_4$.

We label the three nontrivial involutions by
\[
\begin{array}{c|ccc}
 &u&v&w\\ \hline
\sigma_1&u&-v&-w\\
\sigma_2&-u&v&-w\\
\sigma_3&-u&-v&w
\end{array}
\qquad
\text{where }\sigma_3=\sigma_1\sigma_2.
\]
Their fixed fields are
\[
K(C)^{\langle\sigma_1\rangle}=K(x,u),\qquad
K(C)^{\langle\sigma_2\rangle}=K(x,v),\qquad
K(C)^{\langle\sigma_3\rangle}=K(x,w).
\]
Thus the intermediate curves are
\[
H_1:u^2=A_2 A_3,\qquad
H_2:v^2=A_1 A_3,\qquad
H_3:w^2=A_1 A_2
\]
with the genera:
\[
g(H_1) = k_2 + k_3 + \epsilon - 1, \qquad g(H_2) = k_1 + k_3 + \epsilon - 1, \qquad g(H_3) = k_1 + k_2 + \epsilon - 1.
\]

The curve $C$ is the smooth projective curve with the function field $K(C)$. At every point of $S_i$, the cover $C \to \mathbb{P}^1$ has ramification index $2$ while it is unramified away from $S_1 \cup S_2 \cup S_3$. Hence its branch locus is exactly $S$. Riemann-Hurwitz formula therefore gives
$$g(C) = n_1 + n_2 + n_3 - 3.$$
Conversely, in a connected \(V_4\)-cover, let \(S_i\) be the branch values with inertia \(\langle\sigma_i\rangle\). The quotient by \(\langle\sigma_i\rangle\) is branched over \(S_j\sqcup S_k\), so all the sums \(n_j+n_k\) are positive and even.

\subsection{The fibre product diagram}\label{kleinfourdiagram}

The curve $C$ can equivalently be obtained as the normalization of the fibre product of any two of the intermediate curves:
\[
C \cong \operatorname{Norm}\left(H_1 \times_{\mathbb P^1} H_2\right) \cong \operatorname{Norm}\left(H_1 \times_{\mathbb P^1} H_3\right) \cong \operatorname{Norm}\left(H_2 \times_{\mathbb P^1} H_3\right).
\]
The resulting diagram is
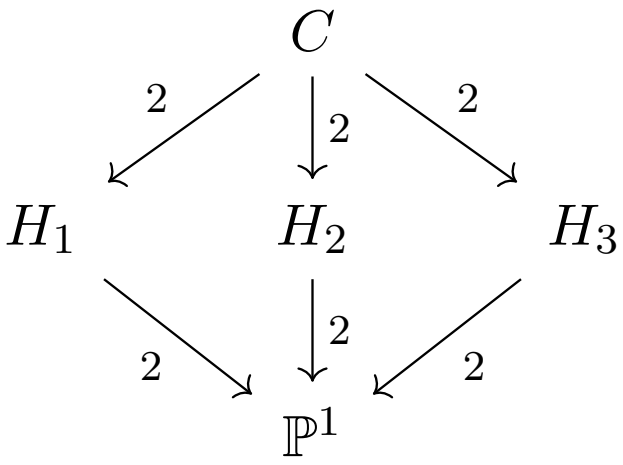
\[
\begin{tikzcd}
& C \arrow[dl, "2"'] \arrow[d, "2"] \arrow[dr, "2"] & \\
H_1 \arrow[dr, "2"'] & H_2 \arrow[d, "2"] & H_3 \arrow[dl, "2"] \\
& \mathbb P^1 &
\end{tikzcd}
\]
where the labels indicate the degrees of the maps. With two positive-genus factors, these normalized fibre products are
the generalized Howe curves of Katsura and Takashima \cite[Section 4]{KT23}.

\subsection{Ramification of the double covers}
Let
\[
p_i: C \longrightarrow H_i, \qquad h_i: H_i \longrightarrow \mathbb{P}^1
\]
be the intermediate double covers and the degree-two quotient maps for $i=1,2,3$. Since $H_i \to \mathbb{P}^1$ is branched over the two sets $S_j \cup S_k$, the points of $S_i$ are unramified in $H_i$. The double cover $p_i$ is therefore branched precisely over the inverse image of $S_i$.

Let $B_i$ be the branch divisor of $p_i$ on $H_i$. Writing $D_i = \sum_{p \in S_i} p$, we obtain its branch divisor as $B_i = h_i^* D_i$.
Hence
\[
\deg B_i = 2|S_i| = 2(2k_i + \epsilon), \qquad i = 1, 2, 3.
\]

\subsection{The line bundles defining the double covers}

The line bundles in the branch-data construction
are on $\mathbb P^1$ and define the covers $H_i\to\mathbb P^1$.
We now compute the line bundle on $H_i$ defining $C\to H_i$.

\begin{theorem}\label{thm:klein-line-bundles}
Consider the three-set construction above and write
\[
h_i:H_i\to\mathbb P^1,
\qquad
p_i:C\to H_i.
\]

For distinct indices $\ell \neq i$, let
\[
W_{i,\ell}
=
\sum_{a\in S_\ell}w_{i,a},
\]
where $w_{i,a}$ is the unique ramification point of $h_i$
above $a$. Then the line bundle $L_i$ defining $p_i$ is
\[
L_i
\simeq
\mathcal O_{H_i}
\left(
W_{i,\ell}+\frac{n_i-n_\ell}{2}g^1_2
\right).
\]
In the notation $n_a=2k_a+\epsilon$, this becomes
\[
L_i
\simeq
\mathcal O_{H_i}
\left(W_{i,\ell}+(k_i-k_\ell)g^1_2\right).
\]
The formula gives the same line bundle if $\ell$ is replaced by the remaining index $j$.
\end{theorem}

\begin{proof}
It suffices to consider $p_1:C\to H_1$. The line bundle
\[
L_1=
\mathcal O_{H_1}
\left(W_{1,3}+\frac{n_1-n_3}{2}g^1_2\right)
\]
satisfies
$
L_1^{\otimes2}\simeq\mathcal O_{H_1}(B_1)$.
We now identify it as the line bundle defining $p_1$.
Choose an affine coordinate with $\infty\notin S_1\cup S_2\cup S_3$, and put $F_\infty=h_1^*(\infty)$, so that $F_\infty\sim g^1_2$.
The equations
\[
u^2=A_2(x)A_3(x),\qquad v^2=A_1(x)A_3(x)
\]
give
\[
K(C)=K(H_1)\left(\sqrt{\frac{A_1(x)}{A_3(x)}}\right).
\]
Hence, putting $q = \frac{A_1(x)}{A_3(x)}$, $q$ is a rational function defining the quadratic extension
$K(C)/K(H_1)$. We next compute its divisor. On $H_1$,
\[
\operatorname{div}\left(q\right)
=B_1-2W_{1,3}-(n_1-n_3)F_\infty.
\]
Thus, with
\[
\Delta=W_{1,3}+\frac{n_1-n_3}{2}F_\infty,
\]
the function $A_1(x)/A_3(x)$ defines a section of $\mathcal O_{H_1}(2\Delta)$ with zero divisor $B_1$.
Its associated double cover defined by $\mathcal O_{H_1}(\Delta)$ is smooth, since $B_1$ is reduced and has function field $K(C)$. Consequently,
\[
L_1\simeq\mathcal O_{H_1}(\Delta)
\simeq\mathcal O_{H_1}\left(
W_{1,3}+\frac{n_1-n_3}{2}g^1_2
\right).
\]
Substituting $n_a=2k_a+\epsilon$ gives the formula with coefficient $k_1-k_3$.

Finally, the equation $u^2=A_2(x)A_3(x)$ gives
\[
\operatorname{div}_{H_1}(u)
=
W_{1,2}+W_{1,3}
-\frac{n_2+n_3}{2}F_\infty.
\]
(as $\deg A_2 + \deg A_3 = n_2 + n_3$, it has a pole of order $\frac{n_2 + n_3}{2}$ along the fibre $F_\infty$). Since this divisor is principal and $F_\infty \sim g^1_2$, we obtain
\[
W_{1,2} + W_{1,3} \sim \frac{n_2 + n_3}{2} g^1_2.
\]
Hence
\[
W_{1,2}+\frac{n_1-n_2}{2}g^1_2
\sim
-W_{1,3}+\frac{n_1+n_3}{2}g^1_2
\sim
W_{1,3}+\frac{n_1-n_3}{2}g^1_2.
\]
Thus exchanging the two complementary Weierstrass divisors gives the same line bundle.
\end{proof}

Theorem \ref{thm:klein-line-bundles} determines the defining line bundles from the branch partition. We now start with a prescribed double cover of a hyperelliptic curve and ask when it arises from such a partition. The following criterion is expressed directly in terms of the branch divisor and the Weierstrass points of the base curve. For the general ramified lifting problem, see \cite{CT03}.

\begin{theorem}[Klein criterion]\label{thm:intrinsic}
Let $h:H\to\P^1$ be hyperelliptic of genus $g\geq2$, with Weierstrass points $W = \{w_1, w_2, \ldots, w_{2g+2}\}$. Let $f:C\to H$ be a connected double cover, with branch divisor $B_f$ of degree $2n$, $n\geq0$ and defining bundle $\eta$. The following conditions are equivalent:
\begin{enumerate}[label=(\roman*)]
\item $\iota_H$ lifts to an involution of $C$.
\item $h\circ f$ is a Klein four cover.
\item[(iii)] $B_f=h^*D$ for a reduced divisor $D$ of degree $n$
supported away from $h(W)$.
\end{enumerate}
For fixed $H$ and $D$ as in {\rm (iii)}, the connected covers
over the identity of $H$ are indexed by subsets $T\subseteq W$
of cardinality $t\equiv n\pmod 2$, up to replacing $T$ by
$W\setminus T$. If $n=0$, exclude $T=\varnothing$ and $T=W$.
The corresponding line bundle is
\begin{equation}
\eta\simeq\mathcal O_H\left(W_T+\frac{n-t}{2}g^1_2\right).
\end{equation}
If $H_\sigma\to\mathbb P^1$ is branched over
$\operatorname{Supp}(D)\sqcup h(T)$, the first projection
from the normalization of $H\times_{\mathbb P^1}H_\sigma$ is
isomorphic to $f$ over $H$. Exchanging $T$ and $W\setminus T$
exchanges the two additional intermediate quotients.
\end{theorem}

\begin{proof}
Lemma \ref{lem:order-of-lift} gives the equivalence of {\rm (i)} and {\rm (ii)}. A lift which is an involution preserves $B_f$, and Lemma \ref{lem:order-of-lift} shows that $B_f$ is disjoint from $W$. Thus its points occur in pairs interchanged by $\iota_H$, which gives {\rm (iii)}. Conversely, assume {\rm (iii)} and write
$\eta\simeq\mathcal O_H(E)$ with $\deg E=n$. Since
$p+\iota_H(p)\sim g^1_2$ for every $p\in H$, we have
\[
E+\iota_H^*E\sim n g^1_2\sim B_f\sim 2E.
\]
Hence $\iota_H^*\eta\simeq\eta$. The involution preserves
$B_f$ and therefore lifts to $C$. Its lifts are involutions
by Lemma \ref{lem:order-of-lift}, since $f$ is unramified over $W$.

For a lift $\sigma$, put $H_\sigma=C/\langle\sigma\rangle$.
Let $T$ consist of the points of $W$ whose two preimages in
$C$ are exchanged by $\sigma$. The branch locus of
$H_\sigma\to\mathbb P^1$ is $\operatorname{Supp}(D)\sqcup h(T)$.
Thus $t\equiv n\pmod 2$, and the three-set construction
gives the fibre product description. Theorem \ref{thm:klein-line-bundles}, applied with $S_1=\operatorname{Supp}(D)$ and $S_3=h(T)$, gives the stated line bundle. Conversely, for any admissible $T$,
these branch sets construct a connected fibre product.
Its first projection has branch divisor $h^*D$ and the
displayed defining line bundle, again by Theorem \ref{thm:klein-line-bundles}. The other lift exchanges the roles of $T$ and $W\setminus T$. An isomorphism over $H$ carries a lift to one of the two lifts, so these are exactly the identifications between subsets. For $n>0$ this gives $2^{2g}$ covers. For $n=0$ the pair $\{\varnothing,W\}$ gives the trivial line bundle and is excluded, giving $2^{2g}-1$ connected covers.
\end{proof}

For a fixed paired branch divisor, the Weierstrass-subset expression identifies the defining square root
and records the genera of the two additional quotients. These are the data used below to describe the
components and the degrees over fixed hyperelliptic branch data. For the distinguished tower, we take $H_1=H$, $p_1=f$ and $h_1=h$,
so that $B_1=B_f$ and $L_1\simeq\eta$. The three branch sets are
\[
S_1=\operatorname{Supp}(D),\qquad
S_3=h(T),\qquad
S_2=h(W\setminus T)
\]
and $|S_1|=n,|S_3|=t,
|S_2|=2g+2-t.$
Applying the Riemann-Hurwitz formula to these three double quotients gives the following:

\begin{cor}\label{cor:q}
Under Theorem \ref{thm:intrinsic}, let $\sigma$ be the lift with quotient $H_\sigma$ and let $\tau$ be the deck involution of $f$. Let \(T\subseteq W\) consist of the points \(w\) for which \(\sigma\)
exchanges the two points of \(f^{-1}(w)\), and put \(t=|T|\). Then
\begin{align*}
g(C)&=2g+n-1,\\
g(C/\langle\sigma\rangle)&=\frac{n+t}{2}-1, &
g(C/\langle\tau\sigma\rangle)&=g+\frac{n-t}{2},\\
\operatorname{Fix}(\sigma)&=f^{-1}(W \setminus T), &
\operatorname{Fix}(\tau\sigma)&=f^{-1}(T).
\end{align*}
In particular, a lift which is an involution with quotient genus $q$ exists exactly when
\begin{equation}\label{eq:q}
B_f=h^*D,\qquad |T|=2q+2-n,\qquad
\eta\simeq\O_H\bigl(W_T+(n-q-1)g^1_2\bigr),
\end{equation}
provided $0\leq|T|\leq2g+2$. For $n=0$, $T = \emptyset$ and $T = W$ are excluded. The other quotient has genus $g+n-q-1$.
\end{cor}

\subsection{Classical examples}
\label{subsec:classical-examples}

We record two classical cases of
Theorem \ref{thm:intrinsic} and Corollary \ref{cor:q}.

\subsubsection{Hyperelliptic criterion ($q=0$)}
If \(C\) is hyperelliptic, its hyperelliptic involution \(\iota_C\)
commutes with \(\tau\) and descends to a nontrivial involution of \(H\),
since \(g(H)\ge 2\). Its quotient \(C/\langle\iota_C,\tau\rangle\) is
rational because it is a quotient of \(C/\langle\iota_C\rangle\simeq\mathbb P^1\).
Thus \(\iota_C\) lifts \(\iota_H\). Conversely, a lift with rational quotient
makes \(C\) hyperelliptic, so Corollary \ref{cor:q} applies with \(q=0\).
Thus $C$ is hyperelliptic exactly when $0\leq n\leq2$ and
\[
B_f=h^*(y_1+\cdots+y_n),\qquad
\eta\simeq\O_H\left(\sum_{j=1}^{2-n}w_j+(n-1)g^1_2\right).
\]
The three cases are
\[
\begin{array}{c|c|c}
\deg B_f&\eta&(n_1,n_2,n_3)\\\hline
0&\O_H(w_1-w_2)&(0,2g,2)\\
2&\O_H(w)&(1,2g+1,1)\\
4&\O_H(g^1_2)&(2,2g+2,0).
\end{array}
\]
The descriptions are precisely the criteria appearing in
Borówka-Ortega \cite[Section 3]{BO24}. Thus these cases can be recovered from the intrinsic Klein criterion.

\subsubsection{Mumford's étale construction}
We take
\[
(n_1,n_2,n_3)=(0,2a,2b),
\qquad
a,b\geq1,
\qquad
a+b=g+1.
\]
Since \(n_1=0\), the double cover
\[
f=p_1\colon C\longrightarrow H_1=H
\]
is étale. Its defining two-torsion bundle is
\[
\eta\simeq
\O_H\left(W_{1,3}-b\,g^1_2\right).
\]
The two remaining intermediate quotients have genera $g(H_2)=b-1,
g(H_3)=a-1$.
Every connected étale double cover of $H$ occurs this way, modulo exchanging the two blocks. This is the construction in Mumford \cite{Mum74}.

\section{The Bielliptic Criterion}\label{secbe}

We now apply the three-set construction to the study of bielliptic double coverings of hyperelliptic curves. Let
\[
h:H\longrightarrow\mathbb P^1
\]
be a hyperelliptic double covering, where $H$ has genus
$g\geq2$ and let $\iota_H$ denote the hyperelliptic
involution. We consider a double covering $f:C\longrightarrow H$ with deck involution $\tau$. Suppose that $\iota_H$ admits a lift which is also an involution $\sigma\in\operatorname{Aut}(C)$. Such a lift $\sigma$ commutes with $\tau$ by Lemma \ref{lem:order-of-lift} and the group $\langle\tau,\sigma\rangle\simeq V_4$ acts on $C$ giving a Klein four covering $C\xrightarrow{f}H\xrightarrow{h}\mathbb P^1$. We can therefore apply the construction of Section \ref{sec:klein}.

The two additional intermediate quotients are
\[
E=C/\langle\sigma\rangle,
\qquad
H'=C/\langle\tau\sigma\rangle.
\]
Our aim is to determine when $E$ has genus one. Equivalently,
we ask when the hyperelliptic involution of $H$ admits a
bielliptic lift to $C$.

\begin{definition}
A bielliptic involution $\sigma$ on $C$ is called \emph{compatible with the covering} $f:C\to H$ if
\[
f\circ\sigma=\iota_H\circ f.
\]
Equivalently, $\sigma$ is a bielliptic lift of the
hyperelliptic involution of $H$.
\end{definition}

We first establish a general bound on the number of branch
points of a bielliptic double covering. We then determine the branch divisor and the line bundle defining every compatible bielliptic covering. The cases of coverings branched at two, four, six and eight points will follow from the resulting general criterion.

\subsection{Ramification points and compatibility}
We recall two consequences of the Castelnuovo-Severi inequality, stated here for the specified double cover $f\colon C\to H$
\cite[Proposition 4.2 and Lemmas 4.3 and 4.4(a)]{BKS23}.

\begin{prop}\label{prop:eight-branch-bound}
Let $f:C\to H$ be a double covering of a curve of genus $g\geq2$, branched at $r$ points. If $C$ is bielliptic, then $r\leq8$.
\end{prop}

\begin{proof}
Let $\pi:C\to E$ be a double covering of an elliptic curve. The two degree-two maps $f$ and $\pi$ cannot factor through a common map of degree two as this would identify their quotient curves, which have different genera. The Castelnuovo-Severi inequality gives
\[
g(C)\leq2g(H)+2g(E)+(2-1)(2-1)=2g+3.
\]
On the other hand, Riemann-Hurwitz for $f$ gives
\[
g(C)=2g-1+\frac r2.
\]
Combining the two inequalities gives $r\leq8$.
\end{proof}

\begin{prop}\label{prop:automatic-compatibility}
Let $f:C\to H$ be a ramified double covering of a
hyperelliptic curve of genus at least 2. Suppose that
$g(C)\geq6$. If $C$ is bielliptic, its bielliptic involution is unique and is compatible with $f$.
\end{prop}

\begin{proof}
Two distinct bielliptic involutions would give two independent degree-two maps to elliptic curves.
Castelnuovo-Severi would then imply $g(C)\leq5$. Hence the bielliptic involution $\sigma$ is unique and commutes with the deck involution $\tau$ of $f$. Thus $\tau$ descends to a nontrivial involution $\overline\tau$ on the elliptic curve $E=C/\langle\sigma\rangle$.

Since $f$ is ramified, $\tau$ has a fixed point whose image in $E$ is fixed by $\overline\tau$. An involution of an elliptic curve with a fixed point has quotient $\mathbb P^1$. So,
\[
C/\langle\tau,\sigma\rangle
\simeq E/\langle\overline\tau\rangle
\simeq\mathbb P^1.
\]
The involution induced by $\sigma$ on $H$ therefore has quotient genus 0. By uniqueness of the hyperelliptic
involution, it is $\iota_H$.
\end{proof}

\begin{rem*}
    For a ramified double cover $f \colon C \to H$ with $g(H) \ge 2$, a bielliptic involution $\sigma$ is compatible with $f$ if and only if it commutes with $\tau$. Indeed, if they commute, $\tau$ induces a nontrivial involution of the elliptic curve $C/\langle\sigma\rangle$. A fixed point of $\tau$ maps to a fixed point of this induced involution, so their common quotient is $\P^1$. Thus $\sigma$ induces the hyperelliptic involution of $H$. The converse follows from Lemma \ref{lem:order-of-lift}.
\end{rem*}

\subsection{A general bielliptic criterion}
\label{subsec:bielliptic-criterion}

The bielliptic criterion is the specialization \(q=1\) of Corollary \ref{cor:q}. We retain the notation of Theorem \ref{thm:intrinsic}. We give the following criterion on the branch divisor and the defining line bundle of $f$.

\begin{theorem}\label{thm:bielliptic}
Let $H$ be a hyperelliptic curve of genus \(g\geq2\) with the hyperelliptic map \(h\colon H\to\mathbb P^1\). Let \(f\colon C\to H\) be a connected double covering with reduced branch divisor \(B_f\) of degree \(2n>0\) and defining line bundle \(\eta\).

The hyperelliptic involution of \(H\) admits a bielliptic lift
to \(C\) if and only if \(1\leq n\leq4\) and
\[
B_f=h^*D,\qquad
\eta\simeq
\mathcal O_H\bigl(W_T+(n-2)g^1_2\bigr),
\]
where \(D\) is a reduced divisor of degree \(n\) on
\(\mathbb P^1\), supported away from \(h(W)\) and
\(T\subseteq W\) has cardinality \(4-n\).
For \(n=4\), the divisor \(W_T\) is zero.
\end{theorem}

\begin{proof}
By Corollary \ref{cor:q}, a lift which is an involution with quotient genus one exists exactly when
\[
B_f=h^*D,\qquad
|T|=4-n,\qquad
\eta\simeq
\mathcal O_H\bigl(W_T+(n-2)g^1_2\bigr).
\]
Since \(n>0\), the condition \(|T|\geq0\) gives
\(1\leq n\leq4\).
\end{proof}

For a compatible lift \(\sigma\), put \(E=C/\langle\sigma\rangle\)
and \(H'=C/\langle\tau\sigma\rangle\). Their branch sets on
\(\mathbb P^1\) are \(\operatorname{Supp}(D)\sqcup h(T)\) and
\(\operatorname{Supp}(D)\sqcup h(W\setminus T)\), respectively.
Corollary \ref{cor:q} gives \(g(C)=2g+n-1\) and \(g(H')=g+n-2\) and the following table:
\begin{center}
\begin{tabular}{ccccc}
\hline
\(n\) & \(\eta\) & \(g(H')\) &
\(\lvert\operatorname{Fix}(\sigma)\rvert\) &
\(\lvert\operatorname{Fix}(\tau\sigma)\rvert\) \\
\hline
\(1\) & \(\mathcal O_H(w_1-w_2+w_3)\) & \(g-1\) & \(4g-2\) & \(6\) \\
\(2\) & \(\mathcal O_H(w_1+w_2)\)     & \(g\)   & \(4g\)   & \(4\) \\
\(3\) & \(\mathcal O_H(w_1+g^1_2)\)   & \(g+1\) & \(4g+2\) & \(2\) \\
\(4\) & \(\mathcal O_H(2g^1_2)\)      & \(g+2\) & \(4g+4\) & \(0\) \\
\hline
\end{tabular}
\end{center}
Here the \(w_i\) are the elements of \(T\), and the first case
uses \(2w_2\sim g^1_2\). Both lifts are bielliptic exactly when \((g,n)=(2,1)\). The elliptic branch sets then meet in one point, and their normalized fibre product is the genus-four Howe curve
\cite{How16,KHH20}. The implication that an involution which is the lift of a hyperelliptic involution gives two bielliptic quotients is also recorded in \cite[Lemma 4.5]{JKS20}. We give the branch sets and the defining bundle for the distinguished genus-two quotient.

\begin{prop}[Doubly bielliptic genus-four curves]
\label{prop:doubly-bielliptic-genus-four}
Suppose that \(g(H)=2\) and that \(f\colon C\to H\) is branched
at two points \(P,Q\) and admits a compatible bielliptic involution.
By Theorem \ref{thm:bielliptic}, we have \(Q=\iota_H(P)\) and
may number the Weierstrass points so that
\[
W=\{w_1,\ldots,w_6\},\qquad
\eta\simeq\mathcal O_H(w_1-w_2+w_3),\qquad
y=h(P)=h(Q).
\]
Then \(C\) has genus four and admits two commuting bielliptic
involutions \(\sigma\) and \(\tau\sigma\), each with six fixed
points. Their elliptic quotients \(E\) and \(E'\) are double
covers of \(\mathbb P^1\) branched respectively over
\[
\{y,h(w_1),h(w_2),h(w_3)\},
\qquad
\{y,h(w_4),h(w_5),h(w_6)\}.
\]
Their product is \(\tau\), whose quotient is \(H\).

Conversely, let \(C\) be a genus-four curve equipped with two
distinct commuting bielliptic involutions \(\alpha,\beta\).
Then
\[
C/\langle\alpha,\beta\rangle\simeq\mathbb P^1,
\qquad
H=C/\langle\alpha\beta\rangle
\]
has genus two and \(C\to H\) satisfies the above conditions.
\end{prop}

\begin{proof}
Apply the quotient formulas above with \(g=2\), \(n=1\) and
\(T=\{w_1,w_2,w_3\}\). The first row of the table gives six
fixed points for each lift.

Conversely, let
\[
G=\langle\alpha,\beta\rangle\simeq V_4,\qquad
D=C/G,\qquad
r=|\operatorname{Fix}(\alpha\beta)|.
\]
Both $\alpha$ and $\beta$ are bielliptic, so Riemann-Hurwitz gives $ |\operatorname{Fix}(\alpha)| = |\operatorname{Fix}(\beta)| = 6.$

Riemann-Hurwitz for \(C\to D\) gives
\[
6=4(2g(D)-2)+6+6+r.
\]
Thus \(g(D)=0\) and \(r=2\). Applying Riemann-Hurwitz to
\(C\to H=C/\langle\alpha\beta\rangle\) now gives \(g(H)=2\).
The involutions induced by \(\alpha\) and \(\beta\) on \(H\)
coincide and have quotient \(D\simeq\mathbb P^1\). They are
therefore the hyperelliptic involution of \(H\).
Since \(r=2\), the cover \(C\to H\) is branched at two points.
The case \(n=1\) of Theorem \ref{thm:bielliptic} now gives the
stated branch and line-bundle conditions.
\end{proof}

In the three-set notation, this configuration is
\[
S_1=\{y\},\qquad
S_2=\{h(w_4),h(w_5),h(w_6)\},\qquad
S_3=\{h(w_1),h(w_2),h(w_3)\}.
\]
Thus
\[
(n_1,n_2,n_3)=(1,3,3),\qquad
(H_1,H_2,H_3)=(H,E,E'),
\]
and
\[
C\simeq\operatorname{Norm}(H\times_{\mathbb P^1}E)
 \simeq\operatorname{Norm}(E\times_{\mathbb P^1}E').
\]
The two elliptic branch loci meet precisely at \(y\). These are the classical genus-four Howe curves; see
\cite[Section 2]{KHH20}. For the related analysis of ramified genus-four double covers of genus-two curves through Prym varieties and their degree-four Galois closures, see \cite{BK25}.

The resulting configuration of curves and branch points for doubly bielliptic curves is summarized in the following diagram.

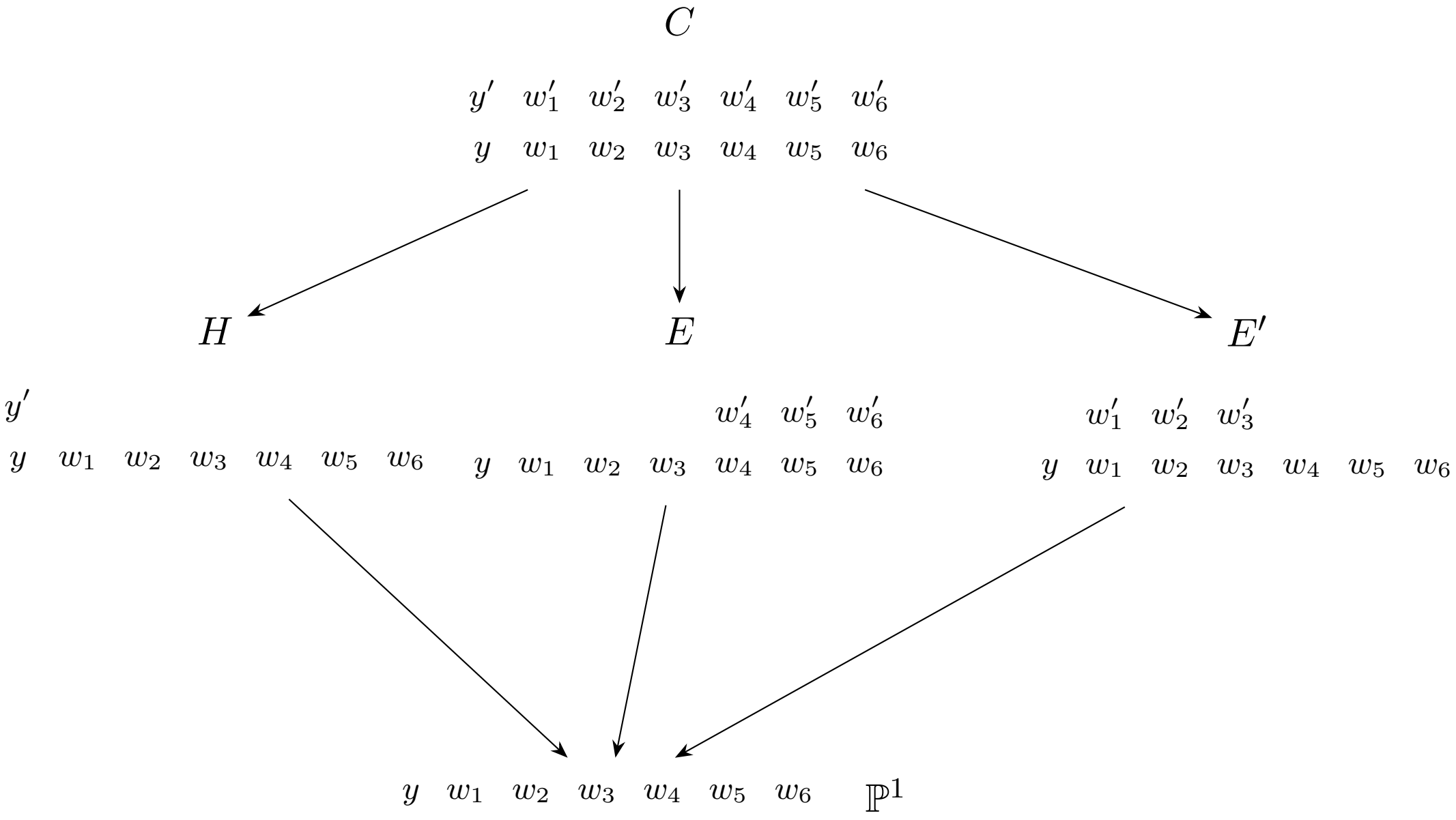
\begin{figure}[h]
\centering
\begin{tikzpicture}[
    >=Stealth,
    curve/.style={font=\normalsize},
    points/.style={font=\footnotesize},
    brace/.style={decorate,decoration={brace,amplitude=5pt}},
]

\node[curve] (Clabel) at (-0.5,6) {$C$};

\matrix (C) [points, below=1pt of Clabel, matrix of math nodes,
    row sep=1pt] {
y' & w_1' & w_2' & w_3' & w_4' & w_5' & w_6' \\
y & w_1 & w_2 & w_3 & w_4 & w_5 & w_6\\
};



\node[curve] (Hlabel) at (-5,3) {$H$};

\matrix (H) [points, below=1pt of Hlabel, matrix of math nodes,
    row sep=1pt] {
y' \\
y & w_1 & w_2 & w_3 & w_4 & w_5 & w_6 \\
};




\node[curve] (Eprimelabel) at (5,3) {$E'$};

\matrix (Eprime) [points, below=0.1cm of Eprimelabel, matrix of math nodes,
    row sep=1pt] {
 & w_1' & w_2' & w_3' &  &  & \\
y & w_1 & w_2 & w_3 & w_4 & w_5 & w_6 \\
};




\node[curve] (Elabel) at (-0.5,3) {$E$};

\matrix (E) [points, below=0.1cm of Elabel, matrix of math nodes, row sep=1pt] 
{
 &  &  &  & w_4' & w_5' & w_6' \\
y & w_1 & w_2 & w_3 & w_4 & w_5 & w_6 \\
};



\node[curve] (Ponelabel) at (1.5,-1.5) {$\mathbb{P}^1$};

\matrix (Pone) [points, left=0.1cm of Ponelabel, matrix of math nodes] 
{
y & w_1 & w_2 & w_3 & w_4 & w_5 & w_6 \\
};


\draw[->] (C) -- (Hlabel);
\draw[->] (C) -- (Elabel);
\draw[->] (C) -- (Eprimelabel);

\draw[->] (H) -- (Pone);
\draw[->] (E) -- (Pone);
\draw[->] (Eprime) -- (Pone);
\end{tikzpicture}
\caption{Points above the seven branch values in the
genus-four tower. On each row, a primed and an unprimed
label indicate two distinct points over the same value
on the bottom line. A label appearing only once on the
$H$, $E$ or $E'$ row denotes a ramification point of
the corresponding map to $\mathbb P^1$.}
\end{figure}

\subsection{Low-genus configurations and compatibility}
\label{subsec:low-genus-compatibility}
Theorem \ref{thm:bielliptic} gives the compatibility criterion for the specified cover \(f\). To study how the distinguished quotient can change when compatibility fails, we first list the Klein branch types in genera four and five, up to permutation of the three sets.
\[
\begin{array}{c|c|c}
g(C)&(n_1,n_2,n_3)&
\text{Intermediate genera, unordered}\\ \hline
4&(1,1,5)&(2,2,0)\\
4&(1,3,3)&(2,1,1)\\
5&(0,2,6)&(3,2,0)\\
5&(0,4,4)&(3,1,1)\\
5&(2,2,4)&(2,2,1)
\end{array}
\]
Indeed, the \(n_i\) have the same parity, at least two are
positive and
\[
n_1+n_2+n_3=g(C)+3.
\]
The intermediate genera follow from the formulas in Section \ref{sec:klein}.

In genus five, the type $(0,4,4)$ has an \'etale map to its
genus-three quotient and two elliptic quotients. With the
genus-two quotient distinguished and ramified, the
compatible bielliptic type is $(2,2,4)$, which has one
elliptic quotient.

Casnati and Del Centina study the strata of genus-four
curves with several bielliptic involutions \cite{CC05}.
For genus five, see the commutation and compatibility
results in \cite[Lemma 2.3]{KMV11} and
\cite[Lemmas 4.10 and 4.11]{BKS23}. The following argument
starts with the deck involution of $f$ and identifies an
alternative hyperelliptic quotient when no bielliptic
involution is compatible with $f$.

\begin{theorem}[Klein four presentations in low genus]
\label{thm:low-genus-klein}
Let $f\colon C\to H$ be a ramified double cover of smooth
connected projective curves over $\mathbb C$, where $H$
is hyperelliptic of genus at least two. Suppose that $C$
is bielliptic and $g(C)\in\{4,5\}$. Then $C$ admits a Klein four Galois covering of $\mathbb P^1$ with an elliptic intermediate quotient. In particular, $C$ arises from the three-set construction.

If $f$ admits no compatible bielliptic involution, there
exist distinct commuting bielliptic involutions
$\alpha,\beta$ such that $\tau\alpha\tau=\beta$,
where $\tau$ is the deck involution of $f$. In this case
\[
 \Gamma=\langle\alpha,\beta\rangle\simeq V_4,
 \qquad C/\Gamma\simeq\mathbb P^1,
 \qquad \tau\notin \Gamma.
\]
The quotient
\[
 H'=C/\langle\alpha\beta\rangle
\]
is hyperelliptic of genus $g(C)-2$, and $C\to H'$ is
compatible with both $\alpha$ and $\beta$. Thus the
hyperelliptic quotient supplied by this presentation
need not be the originally specified quotient $H$.
\end{theorem}

\begin{proof}
Riemann-Hurwitz gives $g(H)=2$ and
$\deg B_f=2$ when $g(C)=4$, and $\deg B_f=4$ when $g(C)=5$.
First, any bielliptic involution $\sigma$ commuting
with $\tau$ gives a Klein four subgroup
$\langle\tau,\sigma\rangle$ with quotient $\P^1$.
Indeed, $\tau$ descends to a nontrivial involution of
the elliptic curve $C/\langle\sigma\rangle$. Since
$f$ is ramified, this induced involution has a fixed
point and therefore has quotient $\P^1$. Consequently,
$\sigma$ induces the hyperelliptic involution on $H$
and is compatible with $f$.

Choose a bielliptic involution $\alpha$ and put
$\beta=\tau\alpha\tau$. If $\beta=\alpha$, the preceding
argument proves the first assertion. Suppose that $\beta\ne\alpha$. Both involutions are bielliptic. Put
\[
 \rho=\alpha\beta,\qquad
 m=\operatorname{ord}(\rho),\qquad
 \Gamma=\langle\alpha,\beta\rangle\simeq D_{2m},
\]
where $D_{2m}$ has order $2m$ and $m\ge2$. We write \(q=g(C/\Gamma)\) and \(h_\rho=g(C/\langle\rho\rangle)\).
Every reflection is conjugate to \(\alpha\) or \(\beta\), so each of the
\(m\) reflection subgroups has quotient genus one. Accola's partition
formula for the rotation subgroup and the \(m\) reflection subgroups gives
\(mg(C)+2mq=mh_\rho+2m\) \cite{Acc69}. Thus
\[
g(C)+2q=h_\rho+2.
\]
Riemann-Hurwitz for the cyclic quotient yields
\[
 2g(C)-2\ge m(2h_\rho-2)
       =m(2g(C)-6+4q).
\]
Since $m\ge2$, these inequalities force $q=0$.
Hence $h_\rho=g(C)-2$ and $m\in\{2,3\}$ if $g(C)=4$ and
$m=2$ if $g(C)=5$.

If $m=3$, then $g(C)=4$ and $\Gamma\simeq \operatorname{Sym}_3$. Its third reflection $\gamma=\alpha\beta\alpha=\beta\alpha\beta$
is conjugate to $\alpha$ and is therefore bielliptic.
Since $\tau$ exchanges $\alpha$ and $\beta$,
\[
 \tau\gamma\tau=\beta\alpha\beta=\gamma.
\]
So $\gamma$ commutes with $\tau$ and thus $\gamma$ is
compatible with $f$, giving a Klein four covering with quotient $\P^1$.

If $m=2$, then $\alpha$ and $\beta$ commute and
$\Gamma\simeq V_4$, with $C/\Gamma\simeq\mathbb P^1$.
Its two elliptic intermediate quotients recover $C$
as their normalized fibre product over $\mathbb P^1$.
This proves the first assertion in every case.

Finally, suppose that $f$ admits no compatible
bielliptic involution. The cases $\alpha=\beta$
and $m=3$ are then excluded, so the preceding
$m=2$ construction applies. Since $\tau$ exchanges
the distinct generators $\alpha,\beta$ of the abelian
group $\Gamma$, it cannot belong to $\Gamma$. The quotient $H'=C/\langle\alpha\beta\rangle$ has genus $g(C)-2$ and double-covers $C/\Gamma\simeq\mathbb P^1$. Thus it is hyperelliptic, and both $\alpha$ and $\beta$ induce its hyperelliptic involution. This proves the remaining assertions.
\end{proof}

\begin{rem*}
    Riemann-Hurwitz formula shows that \(C\to H'\) is branched at two points when
\(g(C)=4\) and is étale when \(g(C)=5\). These are the two-elliptic-quotient
configurations \((1,3,3)\) and \((0,4,4)\) described in the low-genus
families of Section \ref{sec:moduli}.
\end{rem*}

\section{Moduli of Klein coverings}
\label{sec:moduli}

The three-set construction gives a description of the moduli
of Klein coverings in terms of configurations of points on
\(\mathbb P^1\). We first consider the general coverings and then towers with a distinguished hyperelliptic quotient. The genus-four and genus-five families of Section \ref{secbe} arise as special cases.

Throughout this section, all moduli spaces are coarse moduli
spaces over \(\mathbb C\). Isomorphisms of coverings allow
projective changes of coordinate on the target \(\mathbb P^1\). A Klein covering retains its Klein subgroup, while a tower also retains the chosen intermediate quotient. Forgetting these structures gives a separate map to the moduli space of the underlying curves.

\subsection{Configurations and Klein covering structures}
\label{subsec:configuration-moduli}

Recall that \(\mathcal{M}_{0,N}\) parametrizes \(N\) ordered distinct
points on \(\mathbb P^1\), up to projective equivalence. Thus changes of coordinate on \(\mathbb P^1\) are already accounted for in \(\mathcal{M}_{0,N}\). For a Klein covering with labelled nontrivial deck transformations \(\sigma_1,\sigma_2,\sigma_3\), the set \(S_i\) consists of the branch values whose inertia group is
\(\langle\sigma_i\rangle\). Glass and Pries index the irreducible Hurwitz strata of labelled Klein four covers with fixed target by the genera of the intermediate quotients \cite[Proposition 2]{GP05}.
Equivalently, one can index these strata by the branch-block
sizes, since $n_i=g_j+g_k-g_i+1$ for $\{i,j,k\}=\{1,2,3\}$. The following description of the moduli of Klein four covers
is standard \cite{GP05,BR11}. We include it in our notation for use with a distinguished intermediate quotient.

\begin{prop}[Configuration]
\label{thm:moduli}
Let \(\mathbf n=(n_1,n_2,n_3)\) have nonnegative integer entries of the same parity with at least two positive and put $N=n_1+n_2+n_3, G=N-3\geq2$. The coarse moduli space of Klein coverings with labelled
nontrivial deck transformations and \(|S_i|=n_i\) is
\[
\mathcal K^{\mathrm{labelled}}_{\mathbf n}
\simeq
\mathcal{M}_{0,N}/
\bigl(
\operatorname{Sym}_{n_1}\times
\operatorname{Sym}_{n_2}\times
\operatorname{Sym}_{n_3}
\bigr).
\]
If the Klein subgroup is retained but its labels are
forgotten, the corresponding space is
\[
\mathcal K_{\{\mathbf n\}}
\simeq
\mathcal{M}_{0,N}/
\Bigl[
\bigl(
\operatorname{Sym}_{n_1}\times
\operatorname{Sym}_{n_2}\times
\operatorname{Sym}_{n_3}
\bigr)\rtimes\Pi_{\mathbf n}
\Bigr],
\]
where \(\{\mathbf n\}\) denotes an unordered triple and
\[
\Pi_{\mathbf n}\simeq
\begin{cases}
\{1\},
    &\text{if the three cardinalities are distinct},\\
\mathbb Z/2\mathbb Z,
    &\text{if exactly two cardinalities coincide},\\
\operatorname{Sym}_3,
    &\text{if all three cardinalities coincide}.
\end{cases}
\]
Both spaces are irreducible and unirational of dimension $N-3=G$. Their forgetful maps to the coarse moduli space
\(\mathcal M_G\) of genus-\(G\) curves have finite fibres.
\end{prop}

\begin{proof}
An ordered configuration of \(N\) points determines three
labelled blocks of sizes \(n_1,n_2,n_3\). Forgetting the order
inside each block gives the quotient by
\[
\operatorname{Sym}_{n_1}\times
\operatorname{Sym}_{n_2}\times
\operatorname{Sym}_{n_3}.
\]
The construction of Section \ref{sec:klein} associates a connected Klein covering to these blocks.

Conversely, the inertia groups of a labelled Klein covering
recover the three sets \(S_i\). Its intermediate double covers
are branched over
\[
S_2\sqcup S_3,\qquad
S_1\sqcup S_3,\qquad
S_1\sqcup S_2
\]
respectively. Each double cover of \(\mathbb P^1\) is determined by its branch set and their normalized fibre product recovers the original covering. This proves the first description.

Every permutation of the three nontrivial elements of \(V_4\)
is a group automorphism. Within a fixed ordered size triple,
the permutations that preserve the parameter space are
precisely those in \(\Pi_{\mathbf n}\). These permutations act on the internal symmetric groups by permuting the
corresponding factors, giving the stated semidirect product.

In a family, after an \'etale base change, the branch points
can be ordered as disjoint sections. Sending the first three
sections to $0,1,\infty$ gives a map to $\mathcal{M}_{0,N}$. Conversely,
the three-set construction gives a family over the space
of ordered configurations. Two labelled families with
the same branch sections are \'etale-locally isomorphic:
in the defining equations, square roots of units can be
taken after a further \'etale base change. Thus $\mathcal{M}_{0,N}$
is the coarse moduli space with all branch points ordered.
Forgetting the order within each block gives the first
quotient in the statement.

Finally, \(\mathcal{M}_{0,N}\) is rational and irreducible of dimension \(N-3\): three marked points may be placed at \(0,1,\infty\). A finite quotient is therefore irreducible and unirational of the same dimension. A curve of genus \(G\geq2\) has finitely many automorphisms, hence finitely many Klein subgroups and finitely many labellings of their nontrivial elements. A chosen subgroup determines its quotient map up to target isomorphism. The forgetful maps consequently have finite fibres.
\end{proof}

\subsection{Towers with a distinguished hyperelliptic quotient}
\label{subsec:tower-moduli}

We now fix the intermediate map
\[
C\xrightarrow{f}H\xrightarrow{h}\mathbb P^1,
\qquad
g(H)=g\geq2,\qquad
\deg B_f=2n.
\]
We consider the Klein towers characterized by Theorem \ref{thm:intrinsic}. Their data are
\[
B_f=h^*D,\qquad
\eta\simeq
\mathcal O_H\left(
W_T+\frac{n-|T|}{2}g^1_2
\right),
\]
where \(D\) is reduced of degree \(n\), its support is disjoint from \(h(W)\) and $T\subseteq W, |T|\equiv n\pmod2$.

Replacing \(T\) by \(W\setminus T\) exchanges the two
additional intermediate quotients and leaves the covering
\(f\) unchanged. The branch loci of the two other maps to \(\mathbb P^1\), after removing
\(\operatorname{Supp}(D)\), recover the unordered pair
\(\{h(T), h(W\setminus T)\}\).
We therefore put
\[
m=\min\{|T|,2g+2-|T|\}.
\]
The possible values are
\[
0\leq m\leq g+1,\qquad m\equiv n\pmod2,
\]
with \(m=0\) excluded when \(n=0\), since it would give a
disconnected covering.

Set $N=2g+2+n$.
The configurations consisting of the hyperelliptic branch set together with the additional branch-value divisor \(D\) form the space
\[
\mathcal B_{g,n}
=
\mathcal{M}_{0,N}/
\bigl(
\operatorname{Sym}_n\times\operatorname{Sym}_{2g+2}
\bigr).
\]
Equivalently, this is the coarse moduli space of pairs
\((H,B_f)\) for which \(B_f\) is a union of \(n\) distinct
reduced hyperelliptic fibres. We have the following theorem:

\begin{theorem}[Components of the tower space]
\label{thm:towercomponents}
The coarse moduli space of connected Klein towers with
\(g(H)=g\) and \(\deg B_f=2n\) is the disjoint union of
irreducible components \(\mathcal K_{g,n,m}\), indexed by
\[
0\leq m\leq g+1,\qquad m\equiv n\pmod2,
\]
excluding \(m=0\) when \(n=0\). Each component has the description
\[
\mathcal K_{g,n,m}
\simeq \mathcal{M}_{0,N}/\Gamma_{g,n,m},
\]
where
\[
\Gamma_{g,n,m}
=
\begin{cases}
\operatorname{Sym}_n\times
\operatorname{Sym}_m\times
\operatorname{Sym}_{2g+2-m},
    &m<g+1,\\[3pt]
\operatorname{Sym}_n\times
\Bigl[
(\operatorname{Sym}_{g+1}\times\operatorname{Sym}_{g+1})
\rtimes\mathbb Z/2\mathbb Z
\Bigr],
    &m=g+1.
\end{cases}
\]
It is unirational of dimension $\dim\mathcal K_{g,n,m} = 2g+n-1 = g(C).$ The morphism
\[
\mathcal K_{g,n,m}\longrightarrow\mathcal B_{g,n}
\]
which forgets the covering \(f\) and retains \((H,B_f)\) is finite and generically étale, of degree
\begin{equation}\label{eq:tower-degree}
d_{g,n,m}
=
\begin{cases}
\displaystyle\binom{2g+2}{m},
    &m<g+1,\\[6pt]
\displaystyle\frac12\binom{2g+2}{g+1},
    &m=g+1.
\end{cases}
\end{equation}
\end{theorem}

\begin{proof}
Choose \(T\) with \(|T|=m\). In the three-set notation,
\[
S_1=\operatorname{Supp}(D),\qquad
S_3=h(T),\qquad
S_2=h(W\setminus T).
\]
The block \(S_1\) remains distinguished because the quotient
\(H=H_1\) is part of the tower.

If \(m<g+1\), the sizes distinguish the two Weierstrass blocks. The remaining identifications are the permutations within the three blocks, giving
\[
\operatorname{Sym}_n\times
\operatorname{Sym}_m\times
\operatorname{Sym}_{2g+2-m}.
\]
If \(m=g+1\), the two Weierstrass blocks have equal size and
may also be exchanged. This gives the second group in the
statement. Since $N=2g+2+n\geq6$, the covering curve has genus
$N-3\geq3$, so the argument of Proposition \ref{thm:moduli} applies and the coarse moduli interpretation follows.

By Corollary \ref{cor:q}, the unordered pair of genera of the
two additional quotients is
\[
\left\{
\frac{n+m}{2}-1,\;
g+\frac{n-m}{2}
\right\}.
\]
The first entry is the smaller one because \(m\leq g+1\)
and it determines \(m\).  \(m\) is locally constant in smooth families, so the loci corresponding to different values of \(m\) are disjoint and open and closed. Each locus is a finite quotient of the irreducible rational variety \(\mathcal{M}_{0,N}\). It is therefore irreducible and unirational of dimension $N-3=2g+n-1$. Hence these loci are precisely the irreducible components.

The map
\[
\mathcal K_{g,n,m}\longrightarrow\mathcal B_{g,n}
\]
forgets the partition $h(W)=h(T)\sqcup h(W\setminus T)$. For a general pair \((H,B_f)\), there is no nontrivial projective automorphism of \(\mathbb P^1\) preserving separately \(\operatorname{Supp}(D)\) and \(h(W)\).  For $m<g+1$, choosing the smaller Weierstrass block gives $\binom{2g+2}{m}$ possibilities. For $m=g+1$, a subset and its complement determine the same partition, giving $\frac12\binom{2g+2}{g+1}$ possibilities. Equivalently, these numbers are the indices of \(\Gamma_{g,n,m}\) in
\(\operatorname{Sym}_n\times\operatorname{Sym}_{2g+2}\).
Set \(\Gamma_{g,n}=\operatorname{Sym}_n\times\operatorname{Sym}_{2g+2}\).
The map \(\mathcal{M}_{0,N}/\Gamma_{g,n,m}\to \mathcal{M}_{0,N}/\Gamma_{g,n}\) is finite because \(\Gamma_{g,n,m}\subseteq \Gamma_{g,n}\) are finite groups. Over the locus where \(\Gamma_{g,n}\) acts freely, it is finite étale of degree \([\Gamma_{g,n}:\Gamma_{g,n,m}]\).

\end{proof}

\begin{rem*}
    For a fixed \(H\) and a fixed divisor \(B_f=h^*D\), the number of covers in the component \(\mathcal K_{g,n,m}\) counted up to isomorphism over the identity of \(H\) is exactly \(d_{g,n,m}\). Indeed, one chooses an \(m\)-element subset of the fixed Weierstrass set, identifying complementary subsets only when \(m=g+1\).
\end{rem*}

For \(1\leq n\leq4\), Theorem \ref{thm:bielliptic} identifies
the towers admitting a compatible bielliptic involution
with the single component $\mathcal K_{g,n,4-n}$.
Thus this family is irreducible and unirational of dimension
\(2g+n-1\). For fixed \(H\) and \(B_f=h^*D\), its number of
covers is
\begin{equation}\label{eq:compatible-cover-count}
\begin{cases}
10,&(g,n)=(2,1),\\[2pt]
\displaystyle\binom{2g+2}{4-n},&\text{otherwise}.
\end{cases}
\end{equation}
The first case is the only ramified compatible bielliptic case in which the selected Weierstrass block and its complement have the same size.

\subsection{The seven-point genus-four family}
\label{subsec:seven-point-moduli}

For \(g=2\) and \(n=1\), the components \(\mathcal K_{2,1,1}\) and
\(\mathcal K_{2,1,3}\) have dimension four and degrees \(6\) and \(10\)
over \(\mathcal B_{2,1}\). Their additional quotient genera are \((0,2)\)
and \((1,1)\), respectively. The first has hyperelliptic source and the
second is the genus-four Howe family, with
\begin{equation}\label{eq:seven}
\mathcal K_{2,1,3}
\simeq
\mathcal{M}_{0,7}/
\Bigl[
(\operatorname{Sym}_3\times\operatorname{Sym}_3)
\rtimes\mathbb Z/2\mathbb Z
\Bigr].
\end{equation}
Writing \(b_i=h(w_i)\), its configurations are
\[
\bigl(
y;\{b_1,b_2,b_3\},\{b_4,b_5,b_6\}
\bigr).
\]
The point \(y\) is the image of the two branch points of
\(f\) and the six \(b_i\) are the branch values of \(h\). Thus the seven-point configuration is the specialization
\((g,n,m)=(2,1,3)\) of the general tower construction.

Kudo, Harashita and Howe describe the Howe structure map
using a genus-two curve, a partition of its Weierstrass
points into two triples and a conjugate pair of points
\cite[Theorem 3.2 and Corollary 3.3]{KHH20}. These are
the data in \eqref{eq:seven}. The map considered here retains the
genus-two curve and the conjugate pair. There are ten
choices of the unordered partition over the identity of
that curve. For the strata of underlying genus-four curves
with multiple bielliptic structures, see \cite{CC05}.

\subsection{Genus-five families and fixed-base counts}
\label{subsec:genus-five-moduli}

For \(g=2\) and \(n=2\), the components \(\mathcal K_{2,2,0}\) and
\(\mathcal K_{2,2,2}\) have dimension five and degrees \(1\) and \(15\)
over \(\mathcal B_{2,2}\). Their additional quotient genera are \((0,3)\)
and \((1,2)\), respectively. In the compatible bielliptic component
\[
\mathcal K_{2,2,2}
\simeq
\mathcal{M}_{0,8}/
\bigl(
\operatorname{Sym}_2\times
\operatorname{Sym}_2\times
\operatorname{Sym}_4
\bigr),
\]
its three blocks are
\[
\operatorname{Supp}(D),\qquad
h(T),\qquad
h(W\setminus T)
\]
of sizes \(2,2,4\). Although the first two blocks have the same size, they have different roles: the first block is $h(\operatorname{Supp}(B_f))$, while the second lies in the branch set $h(W)$ of $h$. They cannot be exchanged while the quotient \(H\) is retained. If that choice of quotient is also forgotten, the exchange of the two equal blocks becomes an additional symmetry.

There is a second genus-five family with two elliptic
intermediate quotients. It occurs in the étale case $g=3, n=0 \text{ and } m=4$ and has moduli space
\[
\mathcal K_{3,0,4}
\simeq
\mathcal{M}_{0,8}/
\Bigl[
(\operatorname{Sym}_4\times\operatorname{Sym}_4)
\rtimes\mathbb Z/2\mathbb Z
\Bigr].
\]
It is five-dimensional and its degree over \(\mathcal B_{3,0}\) is $\frac12\binom{8}{4}=35$.

The other étale component \(\mathcal K_{3,0,2}\) has degree
\(\binom{8}{2}=28\) and hyperelliptic source. Thus the
\(63=2^6-1\) connected étale covers of a fixed genus-three
hyperelliptic curve split into these two types. In particular, the two bielliptic lifts in \(\mathcal K_{3,0,4}\) belong to an étale tower over a genus-three curve. Among ramified towers with base genus at least two, both lifts are bielliptic only in the genus-four family \(\mathcal K_{2,1,3}\).

We fix a genus-two curve $H$ and a divisor $B_f=h^*D$ as in
Theorem \ref{thm:intrinsic}. The table counts covers up to
isomorphism over the identity of $H$.

\[
\begin{array}{c|c|c|c|c}
\deg B_f & g(C) & \text{Hyperelliptic}
& \text{Bielliptic} & \text{Neither}\\ \hline
2 & 4 & 6 & 10 & 0\\
4 & 5 & 1 & 15 & 0\\
6 & 6 & 0 & 6 & 10\\
8 & 7 & 0 & 1 & 15
\end{array}
\]
Every row contains $2^{2g}=16$ covers. The hyperelliptic entries follow from Corollary \ref{cor:q} with $q=0$ and the compatible bielliptic entries follow from \eqref{eq:compatible-cover-count}. Castelnuovo-Severi makes the two types disjoint since $g(C)\geq4$. Their counts sum to $16$ in the first two rows, so every bielliptic cover with the fixed paired branch divisor in these rows has a compatible involution. In the last two rows, Proposition \ref{prop:automatic-compatibility} makes every bielliptic involution compatible, so the remaining covers are neither hyperelliptic nor bielliptic.

\subsection{Étale hyperelliptic components}

We identify the étale components with the classical
hyperelliptic covering components. In Naranjo's notation \cite{Nar96},
$\mathcal{RH}_{g,t}$ parametrizes the connected \'etale covers with other quotient genera $t$ and $g-t-1$, where $0\leq t\leq\lfloor(g-1)/2\rfloor$. The two blocks have sizes $2t+2$ and $2g-2t$, so
\begin{equation}
\mathcal K_{g,0,2t+2}\simeq \mathcal{RH}_{g,t}. \label{eq:etale-components}
\end{equation}
Both descriptions give the same configuration and hence the same coarse moduli space.

\begin{prop}[The compatible family with $\deg B_f = 8$]\label{prop:naranjo-eight-point}
For $g\geq2$, changing the distinguished intermediate quotient
induces isomorphisms of coarse moduli spaces
\[
\mathcal K_{g,4,0}
\simeq \mathcal K_{g+2,0,4}
\simeq \mathcal{RH}_{g+2,1}.
\]
Thus compatible covers branched at eight points give a ramified presentation of the \'etale hyperelliptic component with additional quotient genera $1$ and $g$.
\end{prop}

\begin{proof}
The sizes of the three set construction $(4,2g+2,0)$ give intermediate quotient genera $g,1,g+2$ and the map to the last quotient is \'etale. Choosing this quotient as distinguished gives $\mathcal K_{g+2,0,4}$. The operation is reversible because $g\geq2$ distinguishes the genus-$g$ quotient from the elliptic one. The second isomorphism follows from the preceding identification \eqref{eq:etale-components} of the \'etale components.
\end{proof}

\begin{rem*}[Comparison with Naranjo's bielliptic components]
A related component description for connected \'etale double
covers of bielliptic curves is recalled by Naranjo
\cite{Nar92}. In the Klein four case, the covering curve is a fibre product of two double covers of an elliptic curve and the components are indexed by the genera of the two other intermediate quotients. Naranjo uses this covering framework as a starting point for his study of the fibres of the Prym map. This is structurally analogous to the description above.
The common quotient in Naranjo's construction is elliptic and \'etale covers of bielliptic curves are considered, whereas in our towers it is $\mathbb{P}^1$ and the isomorphisms above identify components of \'etale covers of hyperelliptic curves.
\end{rem*}

\section{Jacobians and Prym varieties}
\label{sec:jacobians-pryms}
Section \ref{sec:moduli} describes each tower by three branch sets on a common projective line. We now ask how much of this configuration can be recovered from the polarized Prym of the distinguished cover.
We first recall the polarized Jacobian and Prym decompositions
associated with the Klein four coverings considered above.
We then use the embedded quotient Jacobians and their intersection to reconstruct a distinguished covering from its polarized Prym.

We write $JX$ for the Jacobian of a curve $X$, with canonical
principal polarization $\Theta_X$. We use $\sim$ for isogeny
and $\equiv$ for algebraic equivalence. As before, let
\[
 p_i\colon C\longrightarrow H_i=C/\langle\sigma_i\rangle,
 \qquad \sigma_1\sigma_2=\sigma_3,
\]
be the three intermediate double covers, and put $\qquad g_i=g(H_i),\qquad n_i=|S_i|$.

For $\{i,j,k\}=\{1,2,3\}$, the genus formulas are
\[
 g_i=\frac{n_j+n_k}{2}-1,
 \qquad
 g(C)=g_1+g_2+g_3=n_1+n_2+n_3-3.
\]
We use the same symbol $\sigma_i$ for the deck involution
and its induced automorphism of $JC$.

\begin{prop}[Classical Jacobian decomposition]
\label{prop:jacobian-klein-isogeny}
The homomorphism
\[
 \Phi\colon JH_1\times JH_2\times JH_3\longrightarrow JC,
 \qquad (a_1,a_2,a_3)\longmapsto\sum_{i=1}^{3}p_i^*a_i
\]
is an isogeny of degree \(2^{g(C)}\). Its pullback of \(\Theta_C\) is
algebraically equivalent to twice the product principal polarization.
\end{prop}

\begin{proof}
The isogeny decomposition is the Klein four case of
Kani-Rosen \cite{KR89}. The map $\Phi$ is the
adjoint of the polarized norm isogeny of
Katsura-Takashima \cite[Theorem 3]{KT23}. We recall the
norm identities in our notation.
Put $A=JH_1\times JH_2\times JH_3$ with its product
polarization $\Theta_A$, and set $N_i=\operatorname{Nm}_{p_i}$.
We have $N_i p_i^*=[2]$. For $i\ne j$, the involution
$\sigma_i$ induces $[-1]$ on $p_j^*JH_j$, while
$N_i\sigma_i=N_i$. Thus $N_i p_j^*$ has image in $JH_i[2]$
and is zero because $JH_j$ is connected.
Consequently $\Psi\Phi=[2]_A$ for $\Psi=(N_1,N_2,N_3): JC \to A$.
Since $\dim A=g(C)$, both maps are isogenies. Norm and
pullback are adjoint for the principal polarizations,
so $\Phi^*\Theta_C\equiv 2\Theta_A$ and
$(\deg\Phi)^2=\deg[2]_A=2^{2g(C)}$.
\end{proof}

Following \cite[Section~3.3]{BO24}, we use $\boxplus$
for a decomposition into complementary abelian
subvarieties orthogonal with respect to the given
polarization. Their addition map is an isogeny,
not necessarily an isomorphism. In expressions inside
$JC$, the notation $p_i^*JH_i$ denotes the image of the
pullback map. The preceding proposition gives
\[
 JC=
 p_1^*JH_1\boxplus p_2^*JH_2\boxplus p_3^*JH_3.
\]

For a double cover $p_i$, its Prym variety and induced
polarization are
\[
 P(C/H_i)=
 \ker\bigl(\operatorname{Nm}_{p_i}\colon JC\to JH_i\bigr)^0,
 \qquad
 \Xi_i=\Theta_C|_{P(C/H_i)},
\]
where the superscript denotes the identity component.
The same norm identities give
\begin{equation}
 \label{eq:klein-prym-decomposition}
 P(C/H_i)
 =
 p_j^*JH_j\boxplus p_k^*JH_k
 \sim JH_j\times JH_k,
 \qquad \{i,j,k\}=\{1,2,3\}.
\end{equation}
Since $p_i$ is branched at $2n_i$ points, the standard
polarization-type formula is
\begin{equation}
 \label{eq:klein-prym-type}
 \operatorname{type}(\Xi_i)=
 \begin{cases}
  (2^{\,g_i-1}),&n_i=0,\\
  (1^{\,n_i-1},2^{\,g_i}),&n_i>0,
 \end{cases}
\end{equation}
where exponents indicate multiplicities
\cite{Mum74} and \cite[Chapter 12]{BL04}.

If $p_i$ is \'etale, $\Xi_i$ is twice the canonical
principal Prym polarization. In this case Mumford's
hyperelliptic Prym decomposition gives
\[
 P(C/H_i)\simeq JH_j\times JH_k
\]
as principally polarized abelian varieties, with the
canonical principal polarization on the Prym and the
product principal polarization on the right
\cite{Mum74}.

In particular, for a compatible cover \(f\colon C\to H\) branched at \(2n\) points, with elliptic quotient \(E\) and remaining quotient \(H_0\), these results give
\[
 JC\sim JH\times E\times JH_0,
 \qquad P(C/H)\sim E\times JH_0,
 \qquad g(H_0)=g(H)+n-2.
\]
In the eight-branch-point family, the second cover \(C\to H_0\) is
\'etale, so \(P(C/H_0)\simeq JH\times E\) with its canonical principal
polarization. Thus the change of distinguished quotient in the
preceding section also gives the classical product description of the corresponding \'etale Prym.

\begin{rem*}
\begin{enumerate}
\item For complementary Prym factors associated with a pair of composable covers, see Lange and Recillas \cite{LR04}.

    \item For \(n_1=1\) with both \(H_2\) and \(H_3\) of positive genus, the addition map identifies the principally polarized Prym
\((P(C/H_1),\Xi_1/2)\) with
\((JH_2,\Theta_{H_2})\times(JH_3,\Theta_{H_3})\).
This is the Klein case of \cite[Theorem 1.1(3)]{BK25}.  

\item In the bigonal construction for \(C\to H_i\to\mathbb P^1\)
\cite{Pan86,Don92}, the selections over a general fibre form two
orbits with point stabilizers \(\langle\sigma_j\rangle\) and
\(\langle\sigma_k\rangle\). Thus the normalization of the transformed
top curve is \(H_j\sqcup H_k\). Here we compute the restricted
polarizations and the gluing directly from norm and pullback.
\end{enumerate}
\end{rem*}

For the distinguished cover \(p_1:C\to H_1\), we write
\(P=P(C/H_1)\) and \(\Xi=\Xi_1\). The Prym map sends the
isomorphism class of \(p_1\) to that of its polarized Prym,
\[
[p_1]\longmapsto
\begin{cases}
[(P,\Xi)], & n_1>0,\\
[(P,\Xi/2)], & n_1=0.
\end{cases}
\]
On a fixed Klein component, the Prym map is defined as
\[
\operatorname{Pr}\colon
\mathcal K_{g_1,n_1,m}\longrightarrow
\mathcal A_{g_1+n_1-1}^{\delta},
\]
where \(\mathcal A_d^\delta\) is the moduli space of
\(d\)-dimensional polarized abelian varieties of type \(\delta\). Here \(\delta\) is the type of \(\Xi\) when \(n_1>0\) and the principal type when \(n_1=0\). For generic Torelli results on the ramified Prym moduli spaces, see Marcucci-Pirola \cite{MP12} and for covers of elliptic curves, see Marcucci-Naranjo \cite{MN14}.

\subsection{The Prym determines the distinguished cover}
\label{sec:prym-reconstruction}

We now use the embedded quotient Jacobians to recover
the distinguished cover $p_1\colon C\to H_1$ from its
polarized Prym. Throughout this subsection, we assume
\begin{equation}
 \label{eq:general-prym-assumptions}
 g_1\ge2,\qquad n_1,n_2,n_3>0,\qquad g_2,g_3\ge1,\qquad
 n_1\equiv n_2\equiv n_3\pmod2.
\end{equation}
In this subsection each $p_i$ is ramified, so we identify
$JH_i$ with its embedded pullback image in $JC$.
The induced polarization on that image is $2\Theta_{H_i}$
by Proposition \ref{prop:jacobian-klein-isogeny}. Write $K(\Xi)=\ker(\lambda_\Xi)$ for the kernel of the polarization homomorphism. Standard Prym theory gives
\[
JH_1\cap P = K(\Xi)=p_1^*(JH_1[2])
\]
for the ramified double cover $p_1$
\cite{Mum74,BL04}.
 Under our identification with the embedded pullback image, this reads $JH_1\cap P=K(\Xi)=JH_1[2]$. For an elliptic quotient, its Weierstrass points are the
four ramification points of the degree-two map to $\mathbb P^1$. With one such point as origin they form the two-torsion subgroup and the even-subset description below applies.

For points $a,b$ on a curve, $[a-b]$ denotes the corresponding
point of its Jacobian. Differences of Weierstrass points are
two-torsion. We use the description of $JH_i[2]$ by even subsets of the ramification set of $h_i$, with a subset identified with its
complement \cite[Chapter III, Section 7]{Mum84}: pair the
points of a subset and sum their differences. Two even subsets
give the same element exactly when they coincide or are
complementary. In particular, even subsets of a proper subset
of the Weierstrass set give distinct elements.
An abstract isogeny decomposition does not record the identification of the two quotient lines. We compute the embedded intersection of the quotient Jacobians because its common Weierstrass differences retain the branch matching needed for the reconstruction.

\begin{prop}[The intersection of the quotient Jacobians]
\label{prop:general-addition}
The addition map
\[
 M\colon JH_2\times JH_3\longrightarrow P,\qquad
 (a,b)\longmapsto a+b,
\]
is an isogeny of degree $2^{n_1-1}$. Its pullback polarization
$M^*\Xi$ is twice the product principal polarization.
Its kernel is the antidiagonal copy of
\[
 V:=JH_2\cap JH_3\simeq(\mathbb Z/2\mathbb Z)^{n_1-1}.
\]
More explicitly, let $w_{s,i}$ be the Weierstrass point of
$H_i$ above $s\in S_1$, for $i=2,3$. Fix $t\in S_1$.
Then $V$ has the following basis, with equality understood in $JC$:
\begin{equation}
 \label{eq:shared-differences}
 [w_{s,2}-w_{t,2}]=[w_{s,3}-w_{t,3}],
 \qquad s\in S_1\setminus\{t\}.
\end{equation}
\end{prop}

\begin{proof}
The decomposition \eqref{eq:klein-prym-decomposition} for $i=1$ and Proposition \ref{prop:jacobian-klein-isogeny} give the isogeny and its polarization identity.
The polarization homomorphism \(\lambda_{M^*\Xi}\) has degree \(2^{2(g_2+g_3)}\), while \(\lambda_\Xi\)
has degree \(2^{2g_1}\) by \eqref{eq:klein-prym-type}. Taking degrees in
\(\lambda_{M^*\Xi}=M^\vee\lambda_\Xi M\) gives
\(\deg M=2^{g_2+g_3-g_1}=2^{n_1-1}\).
Since both factors are embedded, $\ker M=\{(v,-v):v\in V\}$,
so $|V|=2^{n_1-1}$.

Above $s\in S_1$, the pullbacks of $w_{s,2}$ and $w_{s,3}$
are the same two-point fibre in $C$. Subtracting the analogous
equality above $t$ gives \eqref{eq:shared-differences}. The
displayed elements are two-torsion and independent: a nontrivial relation would give a nonempty even subset of $S_1$
representing zero, whereas the full Weierstrass set of $H_2$
also contains the points above $S_3$. By the standard
two-torsion description, such a relation is impossible.
There are $n_1-1$ independent elements in a group of order
$2^{n_1-1}$, so they form a basis of $V$.
\end{proof}

To recover this intersection from \((P,\Xi)\), we first need to
identify the two embedded quotient Jacobians inside \(P\).

\begin{prop}[Recovering the quotient Jacobians]
\label{prop:general-sign-group}
The polarized Prym determines the unordered embedded pair
$\{JH_2,JH_3\}$. More precisely, the group
\[
 \mathcal G_P=\{\gamma\in\operatorname{Aut}(P,\Xi):
                   \gamma(x)=x\text{ for every }x\in K(\Xi)\}
\]
is $\{1,-1,\sigma_2|_P,\sigma_3|_P\}$.
The identity components of the fixed loci of its two elements
other than $1,-1$ are exactly $JH_2,JH_3$.
All automorphisms here fix the origin and preserve the
polarization class.
\end{prop}

\begin{proof}
We adapt the automorphism argument of Bor\'owka and Ortega \cite[Proposition 5.9 and Corollary 5.11]{BO24}. Under \eqref{eq:general-prym-assumptions} the map $p_1$ is ramified, so its pullback is injective and $J_{H_1} \cap P = K(\Xi) = p_1^*\bigl(J_{H_1}[2]\bigr)$. The addition map $JH_1\times P\to JC$ has kernel $\{(x,-x):x\in K(\Xi)\}$. Thus $(1,\gamma)$, for $\gamma\in\mathcal G_P$, descends to an automorphism $\widetilde\gamma$ of $JC$ fixing $JH_1$ pointwise. It preserves the principal polarization: the pullback polarization is the product of the induced polarizations. Here pullback by an isogeny is injective on N\'eron-Severi groups, so equality after pullback implies equality of the polarization classes.

Strong Torelli gives $\widetilde\gamma=\pm a_J$ for some
$a\in\operatorname{Aut}(C)$. Since $\sigma_1$ acts as $1$
on $JH_1$ and as $-1$ on $P$, it commutes with
$\widetilde\gamma$. Faithfulness of the action on $JC$
implies that $a$ commutes with $\sigma_1$ and descends to $H_1$. If $\widetilde\gamma=a_J$, the descended automorphism acts trivially on $JH_1$, hence is the identity because $g_1\ge2$. Then $a$ is $1$ or $\sigma_1$. Restricting to $P$, we obtain $\gamma = 1$ or $\gamma=-1$.

If $\widetilde\gamma=-a_J$, then by restriction of $\widetilde\gamma$ to $JH_1$ which is the identity, we get that the descended automorphism acts as $-1$ on $JH_1$. By faithfulness on $JH_1$, it is the hyperelliptic involution.
Its lifts are $\sigma_2,\sigma_3$, so $a$ is one of these. Restricting to $P$, we obtain $\gamma = \sigma_3|_P$ or $\gamma=\sigma_2|_P$. There are therefore at most the four stated restrictions; here $\sigma_1|_P=-1$ and $\sigma_3|_P=-\sigma_2|_P$.

All four restrictions occur. They preserve $\Xi$ and
fix $K(\Xi)=JH_1[2]$: on $JH_1$, the involutions
$\sigma_2,\sigma_3$ act as $-1$. On the two summands of
$P$, their actions are respectively $(1,-1)$ and $(-1,1)$. Both summands have positive dimension, so the four restrictions
are distinct. Write \(x=a+b\) with \(a\in JH_2\) and \(b\in JH_3\).
Then \(\sigma_2(x)=a-b\), so \(x\) is fixed by \(\sigma_2\)
exactly when \(2b=0\). Thus
\[
\operatorname{Fix}(\sigma_2|_P)=JH_2+JH_3[2],
\qquad
\operatorname{Fix}(\sigma_3|_P)=JH_3+JH_2[2].
\]
These are finite unions of translates of \(JH_2\) and \(JH_3\),
respectively. Their identity components are therefore \(JH_2\)
and \(JH_3\).
\end{proof}

When $2n_1\geq6$, Naranjo and Ortega's global Prym-Torelli
theorem recovers $p_1\colon C\to H_1$ \cite[Theorem 1.1]{NO22}. Since $g(H_1)\geq2$, the map $h_1$ is unique up to a projectivity, and Theorem \ref{thm:intrinsic} then recovers the three branch sets up to interchange of $S_2$ and $S_3$.

We give a direct proof from the two embedded quotient
Jacobians. Proposition \ref{prop:general-sign-group} recovers them as identity components of fixed loci. Their intersection records which differences of Weierstrass points correspond to the same pair of shared branch values, following the use of Weierstrass data in \cite{BO20,BO24}.
These differences determine the matching, and three matched
branch values determine the identification of the quotient lines.

\begin{theorem}[Prym-Torelli on the Klein locus]
\label{thm:general-positive-prym}
Under \eqref{eq:general-prym-assumptions}, $(P(C/H_1),\Xi)$
determines the distinguished cover $C\to H_1$ up to isomorphism for $n_1\ge3$. It also determines the three-set configuration up to projective equivalence and interchange of $S_2,S_3$.
\end{theorem}

\begin{proof}
Let
\[
 p_1\colon C\longrightarrow H_1,
 \qquad
 p_1'\colon C'\longrightarrow H_1'
\]
be two coverings satisfying the hypotheses, and suppose
that their polarized Prym varieties are isomorphic.
Using such an isomorphism, identify both polarized
Pryms with $(P,\Xi)$. We shall prove that the two
distinguished coverings are isomorphic. The polarization type in \eqref{eq:klein-prym-type} gives the same $n_1$ and $g_1$
for both coverings.

By Proposition \ref{prop:general-sign-group}, the
polarized Prym determines the unordered embedded pair
$JH_2,JH_3$.  In particular, their intersection $V=JH_2 \cap JH_3$ is the same for both coverings.
The polarization induced by $\Xi$ on each of these
subvarieties is twice its canonical principal
polarization. The principal half is unique, since
N\'eron-Severi groups are torsion-free. By Torelli we recover $H_2,H_3$. For \(g_i\geq 2\), we choose the curve isomorphism
\(\phi_i\colon H_i'\xrightarrow{\sim}H_i\) inducing the given
Jacobian identification up to sign. It identifies their Weierstrass sets. The possible Torelli signs act trivially on two-torsion, so the induced identifications preserve $V$ and the classes of Weierstrass-point differences. Interchange the labels so that $g_3\geq g_2$ and thus
$n_2\geq n_3$. Since $n_2+n_3=2g_1+2\geq6$, we have
$n_2\geq3$. Together with $n_1\geq3$, this gives
$g_3=(n_1+n_2)/2-1\geq2$.

For $i=2,3$, let $W_i$ be the ramification set of $h_i$ and let $T_i \subseteq W_i$ consist of the points above $S_1$. We join
distinct points $a,b$ when $[a-b]\in V$. By Proposition \ref{prop:general-addition}
and the even-subset description, $\{a,b\}$ is an edge precisely
when $\{a,b\}\subseteq T_i$ or $W_i\setminus T_i\subseteq\{a,b\}$. With at least three nonshared points, the graph is complete on $T_i$ with isolated vertices elsewhere. With exactly two nonshared points, they form one further edge. In either case $T_i$ is the vertex set of the unique connected component with at least three vertices. This recovers $T_3$, and it also recovers $T_2$ if $n_3\ge2$.

If $n_3=1$ and $g_2\ge2$, retain on $W_2$ only the edges whose
classes occur among the differences $[b-b']$ for distinct
$b,b'\in T_3$. By \eqref{eq:shared-differences}, these classes are exactly the differences of pairs in $T_2$. Since $|W_2|\ge6$, each such class determines its unordered pair. Thus the graph recovers $T_2$.

If $g_2=1$, then $(n_1,n_3)=(3,1)$. Here, two distinct pairs can give the same class. So we choose an origin. Fix an ordering $T_3=\{b_1,b_2,b_3\}$. Let $a_r$ and $a'_r$ be the points matched to $b_r$ on $H_2$ and $H'_2$, respectively. From \eqref{eq:shared-differences}, we get
\[
 [a_r-a_1]=[b_r-b_1]\quad\text{in }V,\qquad r=2,3.
\]
For each covering, take its own point $a_1$ as origin and
identify its elliptic quotient with the common Jacobian
$JH_2$ by $x\mapsto[x-a_1]$. With origins \(a_1\) and \(a'_1\), the points matched to \(b_1,b_2,b_3\) have the same ordered coordinates \((0,v_2,v_3)\) in the common embedded \(JH_2\), where \(v_r=p_3^*[b_r-b_1]\in V\) for \(r=2,3\), by \eqref{eq:shared-differences}.
Thus the two matchings agree pointwise. In these coordinates both quotient
involutions are $[-1]$, with ramification set $JH_2[2]$. Thus the shared subsets $T_2,T_3$ agree for the two coverings in all cases.

For $g_2 \geq 2$, it remains to compare the two matchings. We show that the two coverings induce the same pointwise matching between these subsets. Write $T_2=\{a_1,\ldots,a_{n_1}\}$.
Let $b_r\in T_3$ correspond to $a_r$ for the first
covering and let $b_r'\in T_3$ be the corresponding point for the second covering. Both lists enumerate $T_3$ without
repetition. For each covering, subtracting the identities in
\eqref{eq:shared-differences} relative to a fixed shared
point gives equality of the classes of corresponding
pairs. Hence
\[
 [a_r-a_s]=[b_r-b_s]=[b_r'-b_s']
 \qquad(r\ne s)
\]
inside $P$. Since $JH_3$ is embedded in $P$, the last
two classes are also equal in $JH_3$.

A difference of two distinct Weierstrass points on
$H_3$ determines its unordered pair uniquely. Indeed,
two two-element subsets represent the same
two-torsion class only if they coincide or are
complementary. Since $|W_3|=2g_3+2\ge6$, two such
subsets cannot be complementary. So,
\[
 \{b_r,b_s\}=\{b_r',b_s'\}
 \qquad(r\ne s).
\]
Fix $r$ and choose distinct indices $s,t$ different
from $r$, which is possible because $n_1\ge3$.
Intersecting the equalities for the pairs $(r,s)$
and $(r,t)$ gives
\[
 \begin{aligned}
 \{b_r\}
 &=\{b_r,b_s\}\cap\{b_r,b_t\}\\
 &=\{b_r',b_s'\}\cap\{b_r',b_t'\}\\
 &=\{b_r'\}.
 \end{aligned}
\]
Thus $b_r=b_r'$ for every $r$. The two coverings
induce the same pointwise matching of the shared
Weierstrass sets.

For the two coverings, write the degree-two maps as
\[
 h_i:H_i\to\mathbb P^1,\qquad
 h'_i:H_i\to(\mathbb P^1)',\qquad i=2,3.
\]
The maps $h_2,h'_2$ are quotients by the same involution.
In genus at least two this is the hyperelliptic involution,
and in genus one it is $[-1]$ with the origin chosen above.
Hence there is a projectivity
\[
 U:(\mathbb P^1)'\to\mathbb P^1,\qquad U\circ h'_2=h_2.
\]

Postcompose both primed maps with $U$. Retaining their
notation, we may now regard all four maps as having
target $\mathbb P^1$ and assume that $h_2'=h_2$.
The maps $h_3,h_3'\colon H_3\to\mathbb P^1$ are now
two hyperelliptic quotient maps of the same curve.
Since $g_3\ge2$, uniqueness of that quotient gives a
projectivity
\[
 \psi \colon\mathbb P^1\longrightarrow\mathbb P^1,
 \qquad h_3'=\psi \circ h_3.
\]
For the first covering, put
\[
 s_r=h_2(a_r)=h_3(b_r).
\]
The matching for the second covering is the same, so
\[
 \psi(s_r)
 =h_3'(b_r)
 =h_2'(a_r)
 =h_2(a_r)
 =s_r.
\]
The \(s_r\) are distinct and \(n_1\ge3\), so the projectivity \(\psi\) fixing all of them is the identity. Hence \(h'_3=h_3, h'_2=h_2\). Both coverings consequently give the same three branch sets on the common quotient line:
\[
 S_1=h_2(T_2)=h_3(T_3), \qquad
 S_2=h_3(W_3\setminus T_3), \qquad
 S_3=h_2(W_2\setminus T_2).
\]
Moreover, by the three-set construction, $C$ and $C'$
are the smooth projective normalizations of the same
fibre product $H_2\times_{\mathbb P^1}H_3$. They are therefore isomorphic.

Let $\varphi\colon C\xrightarrow{\sim}C'$ be the
isomorphism obtained from the common normalized fibre
product. The deck operation $(a,b)\longmapsto(\iota_2(a),\iota_3(b))$,
where $\iota_i$ is the deck involution of $h_i$, lifts to $\sigma_1$ on $C$ and $\sigma_1'$ on $C'$. Since $\varphi$ respects the fibre-product construction, we have $\varphi\circ\sigma_1=\sigma_1'\circ\varphi$.
It therefore descends to an isomorphism
\[
 \bar\varphi\colon
 H_1=C/\langle\sigma_1\rangle
 \xrightarrow{\sim}
 C'/\langle\sigma_1'\rangle=H_1',
 \qquad
 \bar\varphi(p_1(x))=p_1'(\varphi(x)).
\]
The formula is well-defined and $\varphi^{-1}$ induces its inverse. Thus, we get $p_1'\circ\varphi=\bar\varphi\circ p_1$,
giving an isomorphism of the distinguished coverings.

Changing coordinates on the common projective line relabels the same construction. Exchanging \(H_2,H_3\) exchanges \(S_2,S_3\) while preserving the simultaneous deck involution. Thus, the recovered distinguished covering is unaffected by that exchange.
\end{proof}

\begin{rem*}
Bor\'owka and Ortega show that the moduli space of \'etale Klein four
covers of hyperelliptic curves of genus three has four irreducible
components and that the Prym map is injective on each of them
\cite[Lemma 1.9 and Theorem 0.1]{BO26genus3}. On the two isotropic
components they recover the covering curve as the normalized fibre
product of two quotient curves over an elliptic curve
\cite[Theorems 3.7 and 4.6]{BO26genus3}. In their proof of \cite[Theorem 3.7]{BO26genus3}, involutions of the polarized Prym single out the two quotient
Jacobians, whose intersection is the embedded Jacobian of the
elliptic base \cite[Proposition 1.12 and Lemma 3.6]{BO26genus3}.
In our setting the Prym is attached to the distinguished double
cover $p_1\colon C\to H_1$ of a Klein four tower over $\mathbb{P}^1$.
The intersection $JH_2\cap JH_3$ is finite (Proposition \ref{prop:general-addition}). Under the hypotheses of Theorem \ref{thm:general-positive-prym}, the common $2$-torsion classes
recover the matching of the ramification points above $S_1$.
Three matched branch values then determine the projectivity
identifying the two quotient lines for the fibre product.
\end{rem*}

\subsection{Prym fibres and low-genus quotients}
When both quotient curves have positive genus and there are fewer than three shared branch values, the identification of their quotient lines can vary while the polarized Prym stays fixed. For the \'etale hyperelliptic components, Naranjo uses Mumford's product formula to bound the dimension of the Prym
image \cite{Nar96}. For two and four branch points, Naranjo and Ortega describe the generic fibres on the hyperelliptic-base locus as birational to \(\mathbb P^2\) and to an elliptic curve, respectively \cite[Theorem 1.2]{NO22}. 
When both $H_2$ and $H_3$ have
positive genus, we describe the families in each nonempty
fibre on a fixed Klein component by varying the identification
of the two quotient lines while keeping the matching of the
shared ramification points fixed. For the components in Proposition \ref{prop:small-prym-fibres} with \(n_1=1,2\), the
generic fibre dimensions of the two maps agree. Since the Klein
component has codimension \(n_1\) in the hyperelliptic-base locus,
its Prym image also has codimension \(n_1\) in the hyperelliptic-base
Prym image.

For the following results, we allow zero branch-set
sizes and rational quotient curves, with the assumptions
specified in each statement.

\begin{prop}\label{prop:small-prym-fibres}
Assume $g_1\ge2$ and $g_2,g_3\ge1$. For $n_1=0,1,2$, each nonempty fibre of the Prym map on the corresponding Klein component has dimension $3-n_1$. Thus, the Prym map is not injective in this case.
\end{prop}

\begin{proof}

Since \(n_1+n_2=2g_3+2\) and \(n_1+n_3=2g_2+2\) are at least four,
we have \(n_2,n_3>0\) for \(n_1=0,1,2\). Thus \(p_2^*,p_3^*\) are
embeddings. For \(n_1=0\), we have \(p_1^*JH_1\simeq JH_1/\langle\eta_1\rangle\),
where \(\eta_1\) defines the étale cover. Mumford's formula \cite{Mum74} identifies
\[
 (P,\Xi/2)\simeq (JH_2,\Theta_{H_2})\times(JH_3,\Theta_{H_3}).
\]
Uniqueness of the principally polarized factors recovers the two Jacobians.
For \(n_1=1,2\), Propositions \ref{prop:general-addition} and \ref{prop:general-sign-group} apply and recover the two Jacobians with their restricted polarizations. Their principal polarizations are the halves of these restrictions. Torelli then recovers the quotient curves.

On a genus-one quotient, the degree-two map is unique up to translation of the curve and a projectivity of the target. Fix their degree-two maps to separate quotient lines and fix a matching of the shared ramification points occurring in the fibre. In suitable coordinates the identifications of the two lines respecting this matching are arbitrary projective maps, maps $z\mapsto az+b$ and maps $z\mapsto az$ respectively, with $a\ne 0$ in the last two cases. Excluding further branch coincidences leaves an open parameter space of dimension $3-n_1$. The branch configurations vary algebraically with the identification, giving a morphism to the tower space of
Theorem \ref{thm:towercomponents}.

The polarized Prym is constant in these families. For \(n_1=0\), this follows from the displayed product formula. For $n_1=1,2$, the fixed matching fixes the kernel in Proposition \ref{prop:general-addition}, so all the Pryms are quotients of the same product $JH_2\times JH_3$ by the same subgroup. Their polarizations agree because their pullbacks are the same doubled product polarization.

An isomorphism of distinguished covers respects the
hyperelliptic involution of $H_1$, hence carries the maps $h_2,h_3$ to the corresponding maps up to interchange. A projectivity preserving one of the fixed branch sets is determined by
the images of any three of its points, so there are only finitely many. Thus only finitely many identifications of the two quotient lines $\P^1$ give coverings isomorphic to any given one. Each family of coverings therefore has dimension $3-n_1$. Conversely, every covering in the Klein component with this polarized Prym has the same quotient curves, up to isomorphism. Starting with their fixed maps $h_2,h_3$, we obtain it by choosing the shared ramification points, matching them and identifying the two quotient lines. There are only finitely many choices of points and matching. Hence all coverings in the fibre occur in
finitely many such families, each of dimension $3-n_1$,
which proves the claimed fibre dimension.
\end{proof}

We now see two special cases when one of the quotient curves is $\P^1$ or an elliptic curve. When \(H_2\) is rational, \(C\) is hyperelliptic. When \(p_1\) is branched at two points, Bor\'owka and Ortega exhibit a one-dimensional family with constant Prym \cite[Corollary 3.2]{BO24}. They also relate the \'etale case to the case of four branch points by changing the distinguished quotient and compute the generic degree of the Prym map in the latter case \cite[Proposition 3.4]{BO24}. The following proposition gives the fibre dimensions in the three-set notation.

\begin{prop}[A rational quotient curve]\label{prop:prym-rational-case}
Assume $g_1\geq2$ and $H_2\simeq\mathbb P^1$. Then
$n_1+n_3=2$ and the nonempty fibres on the corresponding Klein
component have dimensions $2,1,0$ for $n_1=0,1,2$,
respectively.
\end{prop}

\begin{proof}
Since $g_2=0$, the genus formula gives $n_1+n_3=2$.
For \(n_1=0\), Mumford's formula \cite{Mum74} gives
\((P,\Xi/2)\simeq(JH_3,\Theta_{H_3})\). For \(n_1=1\), we have \(n_3=1\), so
\(p_3\) is ramified. Its pullback is an embedding with image \(P\) by \eqref{eq:klein-prym-decomposition},
since \(JH_2=0\), and \((p_3^*)^*\Xi\equiv 2\Theta_{H_3}\) by
Proposition \ref{prop:jacobian-klein-isogeny}. In both cases Torelli recovers \(H_3\), and fixing \(H_3\)
keeps the polarized Prym fixed.
When $n_1=0$, the two values of $S_3$ vary outside the fixed branch set $S_2$. When $n_1=1$, the shared value is chosen from the fixed branch set $S_1\sqcup S_2$, and the single value of $S_3$ varies outside it. There are only finitely many projective transformations
carrying each fixed branch set to itself. Thus only
finitely many choices give isomorphic coverings, and
the fibre dimensions are two and one.

For $n_1=2$, we have $n_3=0$, so $p_3$ is étale. Its
pullback has kernel generated by the nontrivial line bundle
defining $p_3$. Thus
\[
 q=p_3^*:JH_3\longrightarrow P
\]
is an isogeny of degree two, with $q^*\Xi \equiv 2\Theta_{H_3}$. For a fixed polarized Prym, the dual isogeny has the same degree as $q$, so $q^\vee:P^\vee\to(JH_3)^\vee$ also has degree two.
Its kernel is therefore an order-two subgroup of $P^\vee$. There are finitely many such subgroups, and each determines the dual isogeny up to isomorphism. Dualizing back therefore gives finitely many possible $q$. For each such $q$, the identity $q^*\Xi \equiv 2\Theta_{H_3}$ determines the principal polarization and Torelli recovers $H_3$. By Theorem \ref{thm:klein-line-bundles}, the generator of \(\ker q\) is \([w_1-w_2]\), where
\(w_1,w_2\) are the ramification points of \(h_3\) above \(S_1\).
Since \(g_3=g_1+1\ge3\), this class determines the unordered pair
\(\{w_1,w_2\}\). It therefore determines \(S_1\), with \(S_2\) its
complement in the branch set of \(h_3\) and \(S_3=\varnothing\).
The finitely many possibilities for \(q\) give a finite fibre.
\end{proof}

\begin{cor}[Bielliptic case]\label{cor:prym-compatible-bielliptic}
Let $g_1\ge2$ and suppose $H_2=E$ is elliptic. Then
\[
 (n_1,n_2,n_3)=(n_1,\,2g_1+n_1-2,\,4-n_1),\qquad
 g(H_3)=g_1+n_1-2.
\]
For $n_1=0$, the restricted fibre dimension is three if $g_1\ge3$
and two if $g_1=2$. For $n_1=1,2$, the fibre dimensions are two and one, respectively. For $n_1=3$, Theorem \ref{thm:general-positive-prym} recovers
the branch configuration using the shared triple on $E$. For \(n_1=4\), the Prym map on the eight-branch-point component
of Proposition \ref{prop:naranjo-eight-point} is injective.
\end{cor}

\begin{proof}
The equality $g(H_2)=1$ gives $n_1+n_3=4$. Together
with $n_2+n_3=2g_1+2$, this gives the displayed formulas.
The small-branch assertions follow from Propositions
\ref{prop:small-prym-fibres} and
\ref{prop:prym-rational-case}, interchanging $H_2,H_3$
in the case $n_1=0$, $g_1=2$.
For $n_1=3$, we have $n_2=2g_1+1$ and $n_3=1$,
so Theorem \ref{thm:general-positive-prym} applies.
For $n_1=4$ we have $n_3=0$ and $p_1$ has eight branch
points. The injectivity assertion on this component
follows from~\cite[Theorem 1.1]{NO22}.
\end{proof}

For completeness, we record the cases when $H_1$ is $\P^1$ and an elliptic curve.

\begin{rem*}[When $H_1=\P^1$ or $E$]
Suppose $n_1\geq3$ and $n_2+n_3\leq5$. Since
$n_2+n_3=2g_1+2$, we have $g_1=0$ or $1$.
If $g_1=0$, then $P=JC$ with its principal polarization.
Here $g(C)=n_1-1\geq2$, so Torelli recovers $C$ and
$p_1$ is its hyperelliptic quotient. If $H_1$ is elliptic, the generic injectivity
in \cite{MN14} was strengthened to global injectivity
by \cite[Theorem 1.2]{Ike20}.

In both cases the recovered object is the double cover $p_1 \colon C \to H_1$. The possible maps $h_1$ in a Klein tower are obtained by taking the quotients by the involutions of $H_1$ that have rational quotient, preserve $B_1$, and lift to involutions through $p_1$. There are finitely many candidates, since automorphisms preserving the support of $B_1$ act on that finite set with finite kernel. On $\mathbb{P}^1$ three points suffice to determine an automorphism. On an elliptic curve, the subgroup fixing a point is finite. For each such $h_1$, the configuration is recovered up to projective equivalence and interchange of $S_2$ and $S_3$.
\end{rem*}

\subsection*{Statement on AI Use:}
During revision of the manuscript, the author used ChatGPT 6.2 Sol and Claude Opus 5.5 to identify possible errors in the proofs, suggest corrections and improve the exposition. The author reviewed the revisions and takes responsibility for the manuscript.

\printbibliography[heading=bibintoc, title={}]\nocite{*}

\vspace{1cm} 

\noindent
D. S\fakeSC{aikia},  I\fakeSC{nstitute of} M\fakeSC{athematics}, J\fakeSC{agiellonian} U\fakeSC{niversity} in K\fakeSC{raków}, P\fakeSC{oland}\\
\textit{email address:} \href{mailto:dishant.saikia@doctoral.uj.edu.pl}{dishant.saikia@doctoral.uj.edu.pl}

\end{document}